\documentclass[11pt, reqno]{amsart}
\usepackage{amsmath}
\usepackage{amsthm}
\usepackage{amssymb}
\usepackage{amscd}
\usepackage{amsbsy}
\usepackage{epsfig}
\usepackage{graphicx}
\usepackage{psfrag}
\usepackage{bbm}
\let\mathbb\mathbbm
\usepackage{hyperref}
\usepackage{mathrsfs}
\usepackage[UKenglish]{babel}
\usepackage[UKenglish]{isodate}
\usepackage{cleveref}
\usepackage{todonotes}
\usepackage{soul}
\usepackage{xcolor}
\usepackage{enumitem}
\usepackage[T1]{fontenc}
\usepackage[utf8]{inputenc}

\theoremstyle{plain}
\newtheorem{theorem}{Theorem}[section]

\newtheorem{remark}[theorem]{Remark}

\newtheorem{lemma}[theorem]{Lemma}
\newtheorem{corollary}[theorem]{Corollary}

\theoremstyle{definition}
\newtheorem{definition}[theorem]{Definition}

\newtheorem*{claim*}{Claim}
\newtheorem*{notation*}{Notation}

\newtheorem*{lemma*}{Lemma}

\theoremstyle{definition}

\newtheorem{example}{Example}[section]

\def\R{\ensuremath{\mathbb R}}
\def\N{\ensuremath{\mathbb N}}

\def\Z{\ensuremath{\mathbb Z}}

\def\n{\ensuremath{n}}

\def\ie{{\em i.e.}, }

\def\E{\mathbb E}

\def\A{\mathcal{A}}
\def\Z{\mathcal{Z}}

\def\st{such that }

\def\eps{\varepsilon}
\def\ulx{\underline{x}}

\def\uly{\underline{y}}

\def\i{\textbf{i}}

\numberwithin{equation}{section}

\allowdisplaybreaks

\begin{document}

\author[S.~Shaabanian]{Saeed shaabanian}
\address{Mathematical Institute\\
University of St Andrews\\
North Haugh\\
St Andrews\\
KY16 9SS\\
Scotland} 
\email{ss507@st-andrews.ac.uk}
\urladdr{https://ss5071.wixsite.com/saeed-shaabanian}    
\thanks{I would like to thank my supervisor, Prof.\ Mike Todd, for their guidance, valuable insights, and support throughout this research.
I kindly thank Dr.\ Jérôme Rousseau for suggestions to improve on the initial version of this work. I acknowledge financial support from the Handsel Scholarship of the School of Mathematics and Statistics of the University of St Andrews.}

\title{ Almost sure asymptotics of the longest common substring}
\date{\today}
\maketitle

\begin{abstract}
 The behaviour of the longest common substring of two sequences in a symbolic system has been studied in \cite{BLR} in connection with R\'enyi entropy. In this work, we investigate how fast the required matching length can grow while still ensuring that such matches occur almost surely, either eventually or infinitely often. More precisely, we consider the set $F_{n,\kappa(n)}$ of pairs of sequences of lengths $n$ and $\kappa(n)$ that share a common substring longer than a threshold $k_n$. We establish conditions on $(k_n)_n$ under which the sets $\liminf F_{n,\kappa(n)}$ and $\limsup F_{n,\kappa(n)}$ have measure zero or one. The zero measure result requires no mixing assumptions, whereas the full measure result requires either exponential $\alpha$-mixing or polynomial $\psi$-mixing. We also carry out a similar analysis for a single sequence.
\end{abstract}

\section{Introduction}\label{Sec:Int}
The problem of the shortest distance between orbits, or equivalently in the symbolic setting, the longest common substring, originates from a classical question in which Erd\"{o}s and R\'enyi studied the length of the longest head run in the first $n$ tosses of coins in \cite{Re}.

Let $(\Sigma,\sigma)$ be a subshift over a countable alphabet with a metric $d$. For $\ulx:=\left(x_0,x_1,\ldots\right)\in \Sigma$, the orbit of $\ulx$ is $\left\{\sigma^i\ulx\right\}_{i\ge0}$. The question is which of the points in the orbit of $\ulx$ are closer to each other, so we must look at the following quantity $$m_n(\ulx):=\min_{0\le i<j\le n-1}d\left(\sigma^i(\ulx),\sigma^j(\ulx)\right). $$
In view of the metrics well-defined on $(\Sigma,\sigma)$, the metric value decreases as the number of coinciding initial symbols of two elements increases. Therefore, the problem of finding $m_n(\ulx)$ is equivalent to determining \begin{equation}\label{Def:M_n(ulx)}
M_n(\ulx):=\sup \left\{k:\exists\ 0\le i<j\le n-1 : x_{i+l-1}=x_{j+l-1},\ l=0,\ldots,k-1\right\}.\end{equation}
This quantity counts the longest common substring matching among the orbits of the point. The background of this problem dates back to several studies, all of which were conducted under the assumption that the system is equipped with the natural symbolic metric. Initially, in the work \cite{ArWa}, they studied $M_n(X,Y)$, the length of the longest common substring between two i.i.d. stochastic sequences over a finite alphabet. They showed that \begin{equation}\label{Equation: historical convrgence}
\mathbb{P}\left(\lim_{n\to\infty}\frac{M_n(X,Y)}{\log n}=\frac{2}{\log\frac{1}{p}}\right)=1,\end{equation}
where $p=\mathbb{P}\left(X_1=Y_1\right)$, and the constant $-\log p$ is called R\'enyi entropy. Their work was essentially a generalisation of the result obtained by Erd\"{o}s and R\'enyi in \cite{Re}.  This result was later extended in \cite{DKZa} and \cite{DKZb} to topological Markov shifts over finite alphabets. Later, in \cite{BLR}, the authors extend the results to any subshift on a countable alphabet equipped with an invariant probability measure that is either exponentially $\alpha$-mixing or polynomially $\psi$-mixing. In fact, they established an almost sure convergence of \begin{equation}\label{Def: M_n}  
M_n(\ulx,\uly):=\sup \left\{k:\exists\ i,j\le n-k : x_{i+l}=y_{j+l},\ l=0,\ldots,k-1\right\},\end{equation}  to R\'enyi entropy for almost every pair of points. A further extension of this work can be found in \cite{BR}, where a similar result was obtained for orbits of $k$ points for all $k\ge2$. Also in \cite{Ro}, the same result obtained for random sequences in a random environment.  

In \cite{CLR}, the longest common substring problem was studied by considering a certain rule transforming on the sequences. More precisely, a measurable function $f:\A_0^\N\to\A_1^\N$ was assumed for two arbitrary alphabets $\A_0$ and $\A_1$, and the quantity $M_n^f(\ulx,\uly)$ was defined \st counting the maximum matching between $n$-length of $f(\ulx)$ and $f(\uly)$ and the result was analogous to the previous work, where $M_n^f(\ulx,\uly)$ was linked to the R\'enyi entropy of the pushforward measure.

However, the work on $M_n(\ulx)$ was carried out for the first time in \cite{CGR}. They proved \eqref{Equation: historical convrgence} for $M_n(\ulx)$ for subshifts over finite alphabets with a Gibbs measure. Recently, this result has been improved in two directions in \cite{Zh}. B.\ Zhao proved this result for almost sure convergence for subshifts over countable alphabets. In fact, for a countable Markov shift $\left(\Sigma_A,\sigma\right)$ admitting a Gibbs measure $\mu$, 
$$\lim_{n\to +\infty}\frac{M_n(\ulx)}{\log n}=\frac{2}{H_2},$$
for $\mu$-almost every point in $\Sigma_A$, where
\begin{equation}\label{Def:Renyui Ent}
    H_2:=\lim_{n\to\infty}\frac{\log\left(\sum_{Z\in\mathcal{Z}^n}\mu(Z)^2\right)}{-n},
\end{equation}
is called the R\'enyi entropy of $\mu$, where $\mathcal{Z}^n$ is the collection of all $n$-cylinders. R\'enyi entropy does not always exist, but in \cite[Theorem 1]{HV}, for a finite symbolic dynamical system equipped with a weakly $\psi$-mixing measure, Haydn and Vaienti proved that $\mathcal{R}_\mu(t):=\lim_{n\to\infty}\frac{\log \sum_{Z\in\mathcal{Z}^n}\mu(Z)^{1+t}}{-tn}$, converges uniformly. In particular, for a Gibbs measure (see Subsection \eqref{Subsec:Gibbs}), we have $H_2(\mu)=2P_{G}(\phi)-P_{G}(2\phi)$. For infinite alphabet symbolic dynamical systems, R\'enyi entropy is discussed in \cite{GGL}, in particular, for a Gibbs measure, \cite[Lemma 2.12]{Zh} save the same result as in the finite case.

Investigating results related to this question on non-symbolic dynamical systems was first studied in \cite{BLR}. Let $(X,T,\mu)$ be an ergodic measure-preserving dynamical system with the metric $d$. For each pair $x,y \in X$ and $n\in\N$, the closest distance between the orbits of $x,y$ is defined by 
\begin{equation}\label{Def: m_n}
    m_n\left(x,y\right):=\min_{0\le i,j\le n-1} d\left(T^ix,T^jy\right).
\end{equation}
In fact, \cite[Theorems 1,3 and 6]{BLR} established that 
\begin{equation}\label{Equation: Interval map correlation result}
    \lim_{n\to +\infty}\frac{m_n\left(x,y\right)}{-\log n}=\frac{2}{C_\mu},
\end{equation}
under the exponential mixing property to obtain $\ge$, where $C_\mu$ is called the correlation dimension and defined as $$C_\mu:=\lim_{r\to 0} \frac{\log \int\mu\left(B_r(x)\right)d\mu(x)}{\log r}.$$

Later, in \cite{RT}, it was proved that the mixing property can be avoided if one has an appropriate inducing scheme. The results in \cite{BLR} were then extended to the case of arbitrary $k$-points in \cite{BR}.

For a Gibbs-Markov system over a closed interval, B.\ Zhao in \cite{Zh} obtained \eqref{Equation: Interval map correlation result} for $m_n(x)$, if $\mu$ is an absolutely continuous measure with respect to the Lebesgue measure. 

In \cite{GRS}, the closest distance between orbits is studied in random dynamical systems. Recently, the closeness orbits problem has been studied in more detail in \cite{KKPT}. A wide variety of results are obtained in \cite{KKPT}, some hold in a very general setting (see Theorem\ref{Theorem: General Th of KKPT}), while others are established for exponentially mixing dynamical systems on a subspace of $\R^n$ (see Theorem \ref{Th:KKPT,full msr case}).  The authors examined conditions under which asymptotic closeness properties are surely observed. In their approach, they used a sequence of positive numbers such as $(r_n)_n$, and defined the following auxiliary sets 
\begin{align}\label{Def:E_n}
\notag E_n&:=\left\{(x,y)\in X\times X: m_n(x,y)<r_n\right\}\\&= \left\{(x,y)\in X\times X: d(T^ix,T^jy)<r_n \ \ \text{for some}\ 0\le i,j<n\right\}, \end{align}
for any ergodic probability measure preserving dynamical system $(T,\mu)$ on metric space $(X,d)$. First, for a system $(X, T,\mu)$ without additional conditions, they proved
\begin{theorem}\label{Theorem: General Th of KKPT}
     \cite[Theorems 2.1]{KKPT}. Let $(r_n)_n$ be a sequence of positive numbers.
    \begin{enumerate}[label=(\alph*)]
    \item If $n^2\int\mu\left(B_{r_n}(y)\right)d\mu(y)\to 0$, then $\left(\mu\times\mu\right)\left(\liminf E_{n}\right)=0.$
    \item If $n\int\mu\left(B_{r_n}(y)\right)d\mu(y)$ is decreasing and $\Sigma_{n=1}^\infty n\int\mu\left(B_{r_n}(y)\right)d\mu(y)<\infty$, then $$\left(\mu\times\mu\right)\left(\limsup E_{n}\right)=0.$$
    \end{enumerate}
\end{theorem}

Moreover, under exponential mixing conditions, they established conditions that guarantee that $\left(\mu\times\mu\right)\left(\liminf_n E_n \right)=\left(\mu\times\mu\right)\left(\limsup_n E_n \right)=1 $, i.e.,
\begin{theorem}\label{Th:KKPT,full msr case}
    \cite[Corollary 2.8]{KKPT}. Let $X\subset\R^n$. For any exponential mixing probability preserving dynamical system $(X,T,\mu)$ and $(r_n)_n$ a sequence of positive numbers,
    \begin{enumerate}
        \item If $(r_n)_n$ is decreasing and for some $C,\varepsilon>0$, we have
        $$Cn^2\int\mu\left(B_{r_n}(y)\right)d\mu(y)\ge\left(\log n\right)^4\left(\log\log n\right)^{2+\varepsilon},$$
        then $\left(\mu\times\mu\right)\left(\liminf_n E_{n} \right)=1 $.
        \item If for some $h(n)\to \infty$ as $n\to\infty$, we have $n^2\int\mu\left(B_{r_n}(y)\right)d\mu(y)\ge{\left(\log n\right)^2h\left(n\right)},$ then $\left(\mu\times\mu\right)\left(\limsup_n E_{n}\right)=1$.
    \end{enumerate}
\end{theorem}

\begin{remark}
    Theorem \ref{Theorem: General Th of KKPT} has been proved for any two arbitrary dynamical systems, and we only state its conclusion for the one dynamical system case, which is the case needed in this work. Theorem \ref{Th:KKPT,full msr case} is also a consequence of the more general \cite[Theorem 2.4]{KKPT}, which was established for any two separate systems.
\end{remark}

A question now arises. In the symbolic setting, one can ask what results can be obtained about this question. This is the question that we address in this research.

We investigate this question for pairs of orbits of different lengths of distinct points in a countable Markov shift. More precisely, consider a sequence of integers $(k_n)_n$, corresponding to the natural metric, and suppose that it satisfies $k_n\lesssim \log n$. If the system is exponentially $\alpha$-mixing or polynomially $\psi$-mixing, we show that, under a lower bound for the scale $n^2\int\mu\left(B_{r_n}(y)\right)d\mu(y)$, slightly greater than the lower bounds in the intervals, the two orbits almost surely have a common substring eventually or infinitely often (See Theorem \ref{Theorem: Main for diff lngth}). This result is interesting as it shows that, in the symbolic setting, a weaker mixing condition on the system is sufficient to guarantee the results. Furthermore, in addition to the generality concerning the lengths of the orbits compared with the result in Theorem \ref{Th:KKPT,full msr case}, we answer the question for systems with stronger mixing properties, such as $\alpha$-mixing. Furthermore, an immediate corollary follows from this result, extending previous works. In fact, Corollary \ref{Cor1} generalises \cite[Theorem 7]{BLR} by considering the different lengths of orbits.

We further consider the case in which two orbits originate from the same point of the system. In this setting, we obtain improvements analogous to those established for two distinct points (see Theorem \ref{Th:main for single}). The main difference is that, in this case, we can extend the class of systems considered only to symbolic systems with a $\phi$-mixing measure. A direct corollary of this result (see Corollary \ref{Cor2}) extends \cite[Theorem 1.1]{Zh}, which was previously established for Gibbs measures, which are $\psi$-mixing, to systems equipped with an exponentially $\phi$-mixing measure.

Applications of these results include countable Markov shifts with Gibbs measure, as well as Example \ref{Exmp:alpha not psi}, where we exhibit a class of countable Markov shifts that are $\alpha$-mixing but not $\psi$-mixing.

It is worth noting that to find the sufficient conditions for orbits of two distinct points (or the orbit of a single point) to almost surely eventually have a common substring, if the exponent of the decay rate of the polynomial $\psi$-mixing measure is in the interval $(0,1]$, a substantially stronger condition on the scale $n^2\int\mu\left(B_{r_n}(y)\right)d\mu(y)$ is required, involving the inverse of the decay rate power.

The proof strategy used to establish these results follows a common pattern. For each statement, we define a suitable counting map that counts the number of matches occurring between the relevant orbits. We then apply the Borel-Cantelli Lemma and reduce the problem to estimating the expectation of this counting map and obtaining an upper bound for the expectation of its second moment. These estimates yield the conditions required to establish the desired conclusions.

Before concluding this section, we mention one of the most recent works related to orbit closeness. In \cite{BT}, the authors consider an extension of the classical problem of understanding the distribution of sequences of real numbers modulo one. By studying the pair correlation statistics, they show that under suitable mixing assumptions, the pair correlation statistics of an orbit will almost surely exhibit the same asymptotic behaviour as a suitable sequence of i.i.d. random variables. Notably, the notion of orbit closeness in pair correlation makes their proof strategy closely aligned with the approach we take in this work.

\subsection{Layout of the paper.} In Section \ref{Sec: CFS and main Thm}, we introduce the setting and provide some definitions. In Subsection \ref{Subsec: Thrm for diff len}, we state Theorem \ref{Theorem: Main for diff lngth}, which concerns the result for orbits of different lengths. In Subsection \ref{Subsec:single point}, we state Theorem \ref{Th:main for single}, which gives the result for orbits of a single point. Section \ref{Sec:Proof of diff lnght}, is devoted to the proof of Theorem \ref{Theorem: Main for diff lngth} and Corollary \ref{Cor1}, while Section \ref{Sec: proof of single point} contains the proof of Theorem \ref{Th:main for single}. In Section \ref{sec:application}, we present some applications. We discussed systems with the Gibbs measure (Subsection \ref{Subsec:Gibbs}) and systems arising from a binary discrete renewal process (Subsection \ref{Exmp:alpha not psi}).

\subsection{Notation} We denote the indicator function of the set $A$ by $\mathbb{1}_A$.  Also, $B_n\lesssim A_n$ means that there is some $C>0$ \st $B_n\le C A_n$, similarly for $\gtrsim$. Consider $A_n\asymp B_n$ meaning $\frac{1}{C}B_n\le A_n\le CB_n$ for some constant $C>0$. We use the notation $o(A_n)=B_n$, to mean $\lim_n \frac{B_n}{A_n}=0$.

\section{Preliminaries and the Main Theorems}\label{Sec: CFS and main Thm}
We now introduce the setting and the space that will be considered throughout the rest of this work.

Set $\N_0:=\N\cup\{0\}$ and consider a countable alphabet $\A$ and an $\N_0\times\N_0$ transition matrix of $0,1$ entries $(a_{ij})_{ij}$, we define
$$\Omega:=\left\{\ulx=(x_0,x_1,\ldots)\in\A^{\N_0}: x_i\in\A,a_{x_ix_{i+1}}=1, \forall i\in \N_0 \right\}.$$
Let $\sigma:\Omega\to\Omega$ be the shift map defined by $\sigma(\ulx)=(x_1, x_2, \ldots)$ and $\mu$ be an ergodic probability measure
on $(\Omega,\sigma)$ such that $\mu(\sigma^{-1}A)=\mu(A)$ for each measurable subset $A\in\Omega$. Then $(\Omega,\sigma,\mu)$ is called the \textit{one-sided countable Markov shift}.

 For $n\in\N$, the subset $$Z_n=[y_0,\ldots,y_{n-1}]:=\left\{\ulx\in\Omega : y_0=x_0,\ldots,y_{n-1}=x_{n-1}\right\}\subset\Omega,$$ is called an \textit{$n$-cylinder}. Denote the collection of all $n$-cylinders by $\mathcal{Z}^n$, then $\Omega$ has a topology generated by the cylinder sets \ie $\left\{Z_n:Z_n\in \mathcal{Z}^n, \forall n\in\N\right\}$. To denote the $n$-cylinder determined by the first $n$ components of $\ulx\in\Omega$, i.e., $[x_0,\ldots,x_{n-1}]$ we use the notation $Z_n(\ulx)$.




\begin{definition}
We say that $\mu$ is \textit{$\alpha$-mixing} if $$\left|{\mu}\left(E\cap \sigma^{-n-g}F\right)-{{\mu}(E){\mu}(F)}\right|\le \alpha(g),$$
\textit{left $\phi$-mixing}, if $$\left|{\mu}\left(E\cap \sigma^{-n-g}F\right)-{{\mu}(E){\mu}(F)}\right|\le \mu(E)\phi(g),$$
\textit{right $\phi$-mixing}, if 
$$\left|{\mu}\left(E\cap \sigma^{-n-g}F\right)-{{\mu}(E){\mu}(F)}\right|\le \mu(F)\phi(g),$$
and \textit{$\psi$-mixing}, if $$\left|{\mu}\left(E\cap \sigma^{-n-g}F\right)-{{\mu}(E){\mu}(F)}\right|\le \psi(g){\mu}(E){\mu}(F),$$
for all $n$, $E\in\mathcal{Z}^n$, and $F\in\bigcup_{j=0}^\infty\mathcal{Z}^j$ and some $\alpha(g),\phi(g),\psi(g)\to 0$ as $g\to \infty$. 
\end{definition}

\begin{remark}
In this work, whenever we say that $(\Omega,\sigma,\mu)$ is a $\phi$-mixing dynamical system, we mean that the measure is left or/and right $\phi$-mixing. However, in most sources, it refers to what is defined as left $\phi$-mixing. Left and right $\phi$-mixing are asymmetric, but we can derive results for right $\phi$-mixing with slight modifications if we have results for left $\phi$-mixing.
\end{remark}

 The $\alpha$-mixing condition was first studied in \cite{R}, the $\phi$-mixing measure was first defined by Ibragimov in 1962 (see \cite{Ibra62} and \cite{IbraRoz78}), and the $\psi$-mixing condition was introduced in \cite{BHK}. Many features of these properties, along with examples, can be found in \cite[Chapter1]{Doukh95} and \cite{Br}. These measure-theoretic properties are known as \textit{strong mixing conditions}. Note that every $\psi$-mixing measure is a $\phi$-mixing measure and every $\phi$-mixing measure is an $\alpha$-mixing measure. In the applications section, we present some standard examples of these systems.



\subsection{Closeness of orbits of two distinct points}\label{Subsec: Thrm for diff len}

We first study the closeness problem between two orbits with different lengths. In this subsection, we present the corresponding results to Theorem \ref{Th:KKPT,full msr case} in this setting.




Let $\kappa(n)$ be an integer valued increasing map, to investigate the problem for orbits of different lengths, we first rewrite $M_{n}$ defined in \eqref{Def: M_n} as follows in this setting,
\begin{equation*}
M_{n,\kappa(n)}(\ulx,\uly)=\sup \left\{k:\exists\ i\le n-k, j\le\kappa(n)-k : x_{i+l}=y_{j+l},\ l=0,\ldots,k-1\right\}.\end{equation*}
which represents the longest common substring matching among the orbits of different lengths of two distinct points in $\Omega$. 

Let $(k_n)_n$ be a sequence of positive numbers. Then, the term $Y_{k_n}=\sum_{A\in\mathcal{Z}^{k_n}}\mu(A)^{2}$ in symbolic setting has the same notion as $\int\mu(B_{r_n}(\ulx))d\mu(\ulx)$ for some sequence $(r_n)_n$. Therefore, the auxiliary sets similar to $E_{n}$, defined in \eqref{Def:E_n}, can be defined using $(k_n)_n$ as follows.
\begin{align*}
    F_{n,\kappa(n)}&=\left\{(\ulx,\uly)\in\Omega^2: \ x_{i+l}=y_{j+l},\ l=0,\ldots,k-1\ \text{for some } i\le n-k, j\le \kappa(n)-k, k<k_{n}\right\}.
\end{align*}

  As stated in Section \ref{Sec:Int}, our goal is to find some conditions on $(k_n)_n$ which guarantee that we have
$\left(\mu\times\mu\right)\left(\liminf_n F_{n,\kappa(n)} \right)=1$, i.e., for a.e. $(\ulx,\uly)$, for all large enough $n$, there exist $ i\le n-k$ and $ j\le \kappa(n)-k$ \st $x_{i+l}=y_{j+ l}$ for $ l=0,\ldots,k-1$ and $ k<k_n$, and $\left(\mu\times\mu\right)\left(\limsup_n F_{n,\kappa(n)} \right)=1$, i.e., almost surely there are infinitely many $n$ \st there exist $ i\le n-k$ and $ j\le \kappa(n)-k$ \st $x_{i+l}=y_{j+l}$ for $ l=0,\ldots,k-1$ and $ k<k_n$.

We now state the main result of this work. Recall that $Y_{k_n}=\sum_{A\in{\mathcal{Z}^{k_{n}}}}\mu(A)^2$.
\begin{theorem}\label{Theorem: Main for diff lngth}
    Let $(\Omega, \sigma,\mu)$ be a countable Markov shift. Let $(k_n)_n$ be a sequence of positive integers. Assume that $\kappa(n)$ is an integer-valued increasing map.
    
    \textbf{Null case}. If $n\kappa(n)Y_{k_{n}}\to0$, then $$\left(\mu\times\mu\right)\left(\liminf_n F_{n,\kappa(n)} \right)=0, $$ and, if the sequence $(k_n)_n$ is increasing, $\kappa(n)Y_{k_{n}}$ is decreasing, and $\sum_{n=1}^\infty  \kappa(n)Y_{k_{n}}<\infty$, then $$\left(\mu\times\mu\right)\left(\limsup_n F_{n,\kappa(n)}\right)=0.$$
     \textbf{Full measure case}. Let $(k_n)_n$ be increasing \st $k_n\lesssim\log n$ and consider $\kappa(n)\lesssim n$.
     \begin{enumerate}[label=(\alph*)]
       
       \item  If $\mu$ is either $\alpha$-mixing with exponential rate of decay, namely $\alpha(n)\lesssim  \eta^n$ for some $\eta\in(0,1)$, or $\psi$-mixing with $\psi(n)\lesssim n^{-\beta}$ for some $\beta>1$, we assume that $\kappa(n)^2(Y_{k_{n}})\gtrsim (\log n)^{4+\eps}$, for some $\eps>0$, and if $\mu$ is $\psi$-mixing with the rate of decay of $\psi(n)\lesssim\n^{-\beta}$, for some $\beta\in(0,1]$, we assume that $\kappa(n)^2(Y_{k_{n}})\gtrsim (\log n)^{4+\frac{2}{\beta}+\eps}$, for some $\eps>0$. Then $$\left(\mu\times\mu\right)\left(\liminf_n F_{n,\kappa(n)} \right)=1.$$ 
       \item Assume that $\mu$ is either $\alpha$-mixing with exponential rate of decay, or $\psi$-mixing with any rate of decay for $\psi(\cdot)$.  Suppose further that for some $\eps>0$, $\kappa(n)^2(Y_{k_{n}})\gtrsim (\log n)^{2+\eps}$, then
       $$\left(\mu\times\mu\right)\left(\limsup_n F_{n,\kappa(n)}\right)=1$$
     \end{enumerate}
\end{theorem}
\begin{remark}
    If we impose the further assumption $\kappa(n)\gtrsim n$ in the full measure case, clearly it says $\kappa(n)\asymp n$, the only change in the statement is to replace conditions $\kappa(n)^2(Y_{k_{n}})\gtrsim (\log n)^{4+\eps}$, $\kappa(n)^2(Y_{k_{n}})\gtrsim (\log n)^{4+\frac{2}{\beta}+\eps}$ and $\kappa(n)^2(Y_{k_{n}})\gtrsim (\log n)^{2+\eps}$ by $n\kappa(n)(Y_{k_{n}})\gtrsim (\log n)^{4+\eps}$, $n\kappa(n)(Y_{k_{n}})\gtrsim (\log n)^{4+\frac{2}{\beta}+\eps}$ and $n\kappa(n)(Y_{k_{n}})\gtrsim (\log n)^{2+\eps}$, respectively. The quantity $n\kappa(n)Y_{k_n}$ represents the natural scale for the expected number of $k_n$-cylinder matches between orbit segments of lengths $n$ and $\kappa(n)$. However, to obtain the results in Theorem \ref{Theorem: Main for diff lngth}, the condition on $\kappa(n)^2Y_{k_{n}}$ is necessary. The only step in the proof of this statement that requires this condition, and the result cannot be established under the condition based on natural scale, is the expression \eqref{Ineq:III' in alpha mix diff lngth}.
\end{remark}
\begin{remark}
    The special case $\kappa(n)=n$, that is, the case that the orbits of any two distinct points in $(\Omega,\sigma,\mu)$ have the same length, follows directly from Theorem \ref{Theorem: Main for diff lngth} under precisely the same assumptions.
\end{remark}
\begin{remark}\label{Remar: sharper condition}
    Conditions $\kappa(n)^2(Y_{k_n})\gtrsim (\log n)^{4+\eps}$, $\kappa(n)^2(Y_{k_{n}})\gtrsim (\log n)^{4+\frac{2}{\beta}+\eps}$ and $\kappa(n)^2(Y_{k_n})\gtrsim (\log n)^{2+\eps}$ can be weaker. For example, we can consider $\kappa(n)^2(Y_{k_n})\gtrsim (\log\log n)^{4+\eps}$, $\kappa(n)^2(Y_{k_{n}})\gtrsim (\log\log n)^{4+\frac{2}{\beta}+\eps}$ and $\kappa(n)^2(Y_{k_n})\gtrsim (\log\log n)^{2+\eps}$, respectively, but this comes at the cost of an additional restriction on the sequence $(k_n)_n$ of the form $k_n\lesssim \log\log n$.
\end{remark}

\begin{example}
Consider the $\left(\frac{1}{2}-\frac{1}{2}\right)$-Bernoulli shift on $\Omega=\left\{0,1\right\}^{\N}$, then for any $k$-cylinder $A\in\mathcal{Z}^k$, we have $\mu(A)=2^{-k}$. In this case, $Y_k=\sum_{A\in\mathcal{Z}^k}\mu(A)^2=2^k(2^{-k})^2=2^{-k}$, as we have $2^k$ $k$-cylinders. Then by considering $\kappa(n)=\left\lceil\left(\log n\right)^{3+\frac{\eps}{2}}\right\rceil$ for some $\eps>0$ and $(k_n)_n=\left\lceil\frac{2\log\log n}{\log 2}\right\rceil$, we have 
\begin{align*}
\kappa(n)^2(Y_{k_{n}})&= \left\lceil\left(\log n\right)^{6+\eps} 2^{-\frac{2\log\log n}{\log 2}}\right\rceil=\left\lceil \left(\log n\right)^{6+\eps}e^{\log{2^{\left(-\frac{2\log\log n}{\log 2}\right)}}}\right\rceil\\&=\left\lceil\left(\log n\right)^{6+\eps}e^{\left(-\frac{2\log\log n}{\log 2}\right)\log2}\right\rceil=\left\lceil\left(\log n\right)^{6+\eps}e^{\left(\log\left(\log n\right)^{-2}\right)}\right\rceil=
\left\lceil\left(\log n\right)^{4+\eps}\right\rceil,
\end{align*}
 which in fact shows that the assumptions of Theorem \ref{Theorem: Main for diff lngth} are satisfied.
\end{example}
An immediate corollary of Theorem \ref{Theorem: Main for diff lngth} is given below. Note that this result generalises \cite[Theorem 7]{BLR}, since it considers two orbits with different lengths. We provide a proof of this corollary at the end of Section \ref{Sec:Proof of diff lnght}. 
\begin{corollary}\label{Cor1}
     Let $(\Omega, \sigma,\mu)$ be a countable Markov shift. Assume that $\kappa(n)$ is an integer-valued map \st $\log\log n=o(\log\kappa(n))$ and $\kappa(n)\lesssim n$. Consider $\mu$ to be either exponentially $\alpha$-mixing or polynomially $\psi$-mixing. If R\'enyi entropy (defined in \eqref{Def:Renyui Ent}) exists, then for $\left(\mu\times\mu\right)$-almost every $(\ulx,\uly)\in\Omega^2$, 
   \begin{equation}\label{Eq:gnrl of BLR}
       \lim_{n\to +\infty}\frac{M_{n,\kappa(n)}(\ulx,\uly)}{\log \kappa(n)}=\frac{2}{H_2}.
   \end{equation}
\end{corollary}
\begin{remark}
    The condition $\log\log n=o(\log\kappa(n))$ and mixing property on $\mu$ are only required for the direction $\le$ in \eqref{Eq:gnrl of BLR}.
\end{remark}

\subsection{Closeness of orbits of one point}\label{Subsec:single point}

This subsection establishes results concerning the necessary conditions for the closeness of the orbits of a point in $\left(\Omega,\sigma,\mu\right)$.

Suppose $\left(\Omega,\sigma,\mu\right)$ is a symbolic dynamical system. Recall that the longest common substring matching among the orbits of the point $\ulx\in\Omega$ is previously defined in \eqref{Def:M_n(ulx)}. Now, consider a sequence of positive numbers $(k_n)_n$. We define the following set analogously to the one introduced for $F_{n,\kappa(n)}$.
\begin{align*}
   & G_n:=\left\{\ulx\in\Omega: \ x_{i+l}=x_{j+l},\ l=0,\ldots,k-1\ \text{for some } i,j\le n-k\ \text{and}\ k<k_n\right\}.
\end{align*}
Recall that $Y_{k_n}=\sum_{A\in{\mathcal{Z}^{k_n}}}\mu(A)^2$.
\begin{theorem}\label{Th:main for single}
       Let $(\Omega,\sigma,\mu)$ be a countable Markov shift. Let $(k_n)_n$ be a sequence of positive integers \st $k_n\lesssim\log n$.
    
    \textbf{Null case.} Assume that $\mu$ is either a $\phi$-mixing measure with exponential rate of decay, i.e., $\phi(n)\lesssim \zeta^n$ for some $\zeta\in(0,1)$ or a $\psi$-mixing measure with any rate of decay.
    \begin{enumerate} 
    \item   If $n^2Y_{k_n}\to 0$ as $n\to \infty$,  then $$\mu\left(\liminf_n G_{n} \right)=0. $$ 
   \item  If the sequence $\left(nY_{k_n}\right)_n$ be decreasing and $\sum_{n=0}^\infty nY_{k_n}<\infty$,  then $$\mu\left(\limsup_n G_n \right)=0. $$ 
    \end{enumerate}
    \textbf{Full measure case.} Consider $(k_n)_n$ is also increasing.
    \begin{enumerate}[label=(\alph*)]
        \item If $\mu$ is either a $\phi$-mixing measure with exponential rate of decay, i.e. $\phi(n)\lesssim \zeta^n$ for some $0<\zeta<1$ or a $\psi$-mixing measure with $\psi(n)\lesssim n^{-\beta}$ for some $ \beta>1$, we assume $n^2Y_{k_n}\gtrsim \left(\log n\right)^{4+\eps}$ for some $\eps>0$, and if $\mu$ is $\psi$-mixing with $\psi(n)\lesssim n^{-\beta}$ for some $ \beta\in(0,1]$, we suppose that $n^2Y_{k_n}\gtrsim \left(\log n\right)^{4+\frac{2}{\beta}+\eps}$, then $$\mu\left(\liminf_n G_{n} \right)=1. $$ 
        \item Assume that $\mu$ is either a $\phi$-mixing measure with exponential rate of decay, or a $\psi$-mixing measure with any rate of decay. If $n^2Y_{k_n}\gtrsim \left(\log n\right)^{2+\eps},$ for some $\eps>0$  then $$\mu\left(\limsup_n G_{n} \right)=1. $$ 
    \end{enumerate}
\end{theorem}

\begin{remark}
    In none of the four cases of Theorem \ref{Th:main for single} can the stated mixing assumption be replaced by $\alpha$-mixing using the present argument. Indeed, the $\alpha$-mixing estimate leads to an error term of the form $\sum_{A\in\Z^{k_n}}\alpha(\cdot)$, see, for instance, \eqref{Eq:E(Q_n(x))}. Thus, the resulting bound depends crucially on the cardinality of  $\Z^{k_n}$. In contrast, under stronger mixing conditions, their estimates provide the probability-weighted error terms $\sum_{A\in\Z^{k_n}}\mu(A)\phi(\cdot)$ or $\sum_{A\in\Z^{k_n}}\mu(A)^2\psi(\cdot)$, which remove the problematic dependence on the cardinality of the partition. So, $\alpha$-mixing alone is insufficient for our argument unless we make an additional assumption controlling $\sum_{A\in\Z^{k_n}}\alpha(\cdot)$.
\end{remark}

An immediate corollary of Theorem \eqref{Th:main for single} is stated below. Note that this corollary extends \cite[Theorem 1.1]{Zh} to exponentially $\phi$-mixing systems. The proof of this result is the same as the proof of Corollary \ref{Cor1}.
\begin{corollary}\label{Cor2}
     Let $(\Omega, \sigma,\mu)$ be a countable Markov shift. Consider $\mu$ is an exponentially $\phi$-mixing. If R\'enyi entropy (defined in \eqref{Def:Renyui Ent}) exists, then for $\mu$-almost every $\ulx\in\Omega$, 
   \begin{equation}\label{Eq:gnrl of Zh}
       \lim_{n\to +\infty}\frac{M_{n}(\ulx)}{\log n}=\frac{2}{H_2}.
   \end{equation}
\end{corollary}
\begin{remark}
    The mixing property on $\mu$ is only required for the direction $\le$ in \eqref{Eq:gnrl of Zh}.
\end{remark}

\section{Proof of results of orbit closeness of two points}\label{Sec:Proof of diff lnght}

In this section, we first prove Theorem \ref{Theorem: Main for diff lngth} from Subsection \ref{Subsec: Thrm for diff len}, where we studied the closeness of orbits of distinct points. Then we provide a proof of Corollary \ref{Cor1}.

 The overall idea of the proof of Theorem \ref{Theorem: Main for diff lngth} is adapted from \cite[Theorem 2.4]{KKPT}. We also make use of some techniques employed in the proof of \cite[Theorem 7]{BLR}.

\begin{proof}[ Proof of Theorem \ref{Theorem: Main for diff lngth} {\textbf{Null case}}] These statements follow from Theorem \ref{Theorem: General Th of KKPT}. Although Theorem \ref{Theorem: General Th of KKPT} does not explicitly address orbits of different lengths, with minor modifications to its proof, a similar result can be obtained for orbits of different lengths.  \end{proof}

\begin{proof}[ Proof of Theorem \ref{Theorem: Main for diff lngth}  \textbf{Full measure case (a)}]   Here, we show $(\mu\times\mu)\left(\liminf_n F_{n,\kappa(n)}\right)=1$. Let $(k_n)_n$ be a sequence of positive integers \st $k_n\lesssim \log n$, and $\kappa(n)$ be an increasing map \st $\kappa(n)\lesssim n$. We define the following function on $\Omega^2$,
$$\hat{S}_{n,\kappa(n)}(\ulx,\uly):=\sum_{A\in\Z^{k_{2^n}}}\sum_{\substack{i<2^n\\j< {\kappa(2^n)}}}\mathbb{1}_{A}\left(\sigma^{i}(\ulx)\right)\mathbb{1}_{A}\left(\sigma^{j}(\uly)\right),$$
which counts the number of orbits of different lengths of two distinct points $\ulx,\uly$ that have the same first $k_{2^n}$ components. The subsequence $(2^n)_n$ is used in the definition of $\hat{S}_{n,\kappa(n)}(\ulx,\uly)$, since it simplifies the final step of the proof.

Since $(k_n)_n$ is increasing, if for some $n\in\N$, $\hat{S}_{n,\kappa(n)}(\ulx,\uly)\ge1$, then for all $l\ge n$, $\hat{S}_{l,\kappa(l)}(\ulx,\uly)\ge1$. This helps us conclude that if for large $n$, we show that $\hat{S}_{n,\kappa(n)}(\ulx,\uly)\ge1$, then we actually show that $(\ulx,\uly)\in\liminf_n F_{n,\kappa(n)}$ for large $n$, i.e. $(\mu\times\mu)\left(\liminf_n F_{n,\kappa(n)}\right)=1$. Hence, our goal now is proving $\hat{S}_{n,\kappa(n)}(\ulx,\uly)\ge1$ for large $n$. However, there is a well-known technique that allows us to achieve this goal with simpler computations, which we explain below. For the non-negative random variable $\left(\frac{\hat{S}_{n,\kappa(n)}}{\E\left(\hat{S}_{n,\kappa(n)}\right)}-1\right)^2$, and any $\delta>0$, by Markov inequality we have,
$$\left(\mu\times\mu\right)\left(\left(\frac{\hat{S}_{n,\kappa(n)}}{\E\left(\hat{S}_{n,\kappa(n)}\right)}-1\right)^2\ge\delta\right)\le\frac{1}{\delta}\E\left(\frac{\hat{S}_{n,\kappa(n)}}{\E\left(\hat{S}_{n,\kappa(n)}\right)}-1\right)^2.$$ If we have $\sum_{n=1}^\infty\E\left(\frac{\hat{S}_{n,\kappa(n)}}{\E\left(\hat{S}_{n,\kappa(n)}\right)}-1\right)^2<\infty$, then the right hand side is summable. It follows that the left-hand side is also summable. Now, since we have $$\sum_{n=1}^\infty\left(\mu\times\mu\right)\left(\left(\frac{\hat{S}_{n,\kappa(n)}}{\E\left(\hat{S}_{n,\kappa(n)}\right)}-1\right)^2\ge\delta\right)<\infty,$$ by the Borel-Cantelli Lemma, we know that a.s. $\left(\frac{\hat{S}_{n,\kappa(n)}}{\E\left(\hat{S}_{n,\kappa(n)}\right)}-1\right)^2\ge\delta$ holds for at most finitely many $n\in\N$. As $\delta>0$ is arbitrary, we have a.s. $\left|\frac{\hat{S}_{n,\kappa(n)}}{\E\left(\hat{S}_{n,\kappa(n)}\right)}-1\right|\ge\delta$ is true for at most finitely many $n\in\N$. In fact, one can say that a.s. for all $n$ sufficiently large we have $1-\delta<\frac{\hat{S}_{n,\kappa(n)}}{\E\left(\hat{S}_{n,\kappa(n)}\right)}<1+\delta$. Now if we consider $\E\left(\hat{S}_{n,\kappa(n)}\right)\to\infty$, so a.s. $\hat{S}_{n,\kappa(n)}(\ulx,\uly)\to\infty$ which means a.s. $\hat{S}_{n,\kappa(n)}(\ulx,\uly)\ge 1$ for all large enough $n$ which is the desired result. Therefore, our goal reduces to proving $\E\left(\hat{S}_{n,\kappa(n)}(\ulx,\uly)\right)\to\infty$ and $\sum_{n=1}^\infty\E\left(\frac{\hat{S}_{n,\kappa(n)}}{\E\left(\hat{S}_{n,\kappa(n)}\right)}-1\right)^2<\infty$.

First, we prove $\E\left(\hat{S}_{n,\kappa(n)}(\ulx,\uly)\right)\to\infty$. By the linearity of $\E$, we have
\begin{align}\label{comput E}
\notag\E\left(\hat{S}_{n,\kappa(n)}(\ulx,\uly)\right)&= \E\left(\sum_{A\in\Z^{k_{2^n}}}\sum_{\substack{i<2^n\\j< {\kappa(2^n)}}}\mathbb{1}_{A}\left(\sigma^{i}(\ulx)\right)\mathbb{1}_{A}\left(\sigma^{j}(\uly)\right)\right)\\&\notag= \sum_{A\in\Z^{k_{2^n}}}\sum_{\substack{i<2^n\\j< {\kappa(2^n)}}}\E\left(\mathbb{1}_{A}\left(\sigma^{i}(\ulx)\right)\mathbb{1}_{A}\left(\sigma^{j}(\uly)\right)\right)\\&\notag= \sum_{A\in\Z^{k_{2^n}}}\sum_{\substack{i<2^n\\j< {\kappa(2^n)}}}\int_{\Omega}\int_{\Omega}\mathbb{1}_{A}\left(\sigma^{i}(\ulx)\right)\mathbb{1}_{A}\left(\sigma^{j}(\uly)\right)d\mu(\ulx)d\mu(\uly)\\&\notag= \sum_{A\in\Z^{k_{2^n}}}\sum_{\substack{i<2^n\\j< {\kappa(2^n)}}}\int_{\Omega}\int_{\Omega}\mathbb{1}_{\sigma^{-i}A}\left(\ulx\right)\mathbb{1}_{\sigma^{-j}A}\left(\uly\right)d\mu(\ulx)d\mu(\uly)\\&\notag= \sum_{A\in\Z^{k_{2^n}}}\sum_{\substack{i<2^n\\j< {\kappa(2^n)}}}\mu\left(\sigma^{-i}A\right)\int_{\Omega}\mathbb{1}_{\sigma^{-j}A}\left(y\right)d\mu(\uly)\\&\notag= \sum_{A\in\Z^{k_{2^n}}}\sum_{\substack{i<2^n\\j< {\kappa(2^n)}}}\mu\left(\sigma^{-i}A\right)\mu\left(\sigma^{-j}A\right)= \sum_{\substack{i<2^n\\j< {\kappa(2^n)}}}\sum_{A\in\Z^{k_{2^n}}}\mu\left(A\right)^2\\&=2^n {\kappa(2^n)} Y_{k_{2^{n}}}\gtrsim\kappa(2^n)^2\left(Y_{k_{2^{n}}}\right)\gtrsim (n\log2)^{4+\eps}\to \infty,
\end{align}

 where the sixth equality is obtained by the $\sigma$-invariance of $\mu$, in the first estimate we use the fact that $\kappa(n)\lesssim n$, and in the last estimate we use the assumption $\kappa(n)^2\left(Y_{k_{{n}}}\right)\gtrsim (\log n)^{4+\eps}$. Note that, since the mixing property is not needed to obtain \eqref{comput E}, this result holds under the assumption $\kappa(n)^2\left(Y_{k_{{n}}}\right)\gtrsim (\log n)^{4+\frac{2}{\beta}+\eps}$ for the case $\mu$ is $\psi$-mixing with $\psi(n)\lesssim n^{-\beta}$, for some $\beta\in(0,1]$. Hence, $\E\left(\hat{S}_{n,\kappa(n)}(\ulx,\uly)\right)\to\infty$ under both assumptions on $\kappa(n)^2\left(Y_{k_{{n}}}\right)$. Note that we will use the equality $\E\left(\hat{S}_{n,\kappa(n)}(\ulx,\uly)\right)=2^n {\kappa(2^n)} Y_{k_{2^{n}}}$, which was established above.

Now, to show that $\sum_{n=1}^\infty\E\left(\frac{\hat{S}_{n,\kappa(n)}}{\E\left(\hat{S}_{n,\kappa(n)}\right)}-1\right)^2<\infty$, as we have 
\begin{align}\label{Equ:E()^2=E-E/E}
   \notag\E\left(\frac{\left(\hat{S}_{n,\kappa(n)}-\E\left(\hat{S}_{n,\kappa(n)}\right)\right)^2}{\E\left(\hat{S}_{n,\kappa(n)}\right)^2}\right)&=\frac{\E\left(\hat{S}_{n,\kappa(n)}^2\right)+\E\left(\hat{S}_{n,\kappa(n)}\right)^2-2\E\left(\hat{S}_{n,\kappa(n)}\right)^2}{\E\left(\hat{S}_{n,\kappa(n)}\right)^2}\\&=\frac{\E\left(\hat{S}_{n,\kappa(n)}^2\right)-\E\left(\hat{S}_{n,\kappa(n)}\right)^2}{\E\left(\hat{S}_{n,\kappa(n)}\right)^2},
\end{align}
our aim is to show that $\sum_{n=1}^\infty\frac{\E\left(\hat{S}_{n,\kappa(n)}^2\right)-\E\left(\hat{S}_{n,\kappa(n)}\right)^2}{\E\left(\hat{S}_{n,\kappa(n)}\right)^2}<\infty$. To this end, we need to find $\E\left(\hat{S}_{n,\kappa(n)}^2\right)$. First, we have 
\begin{align*}
    \hat{S}_{n,\kappa(n)}^2(\ulx,\uly)&=\left(\sum_{A\in\Z^{k_{2^n}}}\sum_{\substack{i<2^n\\j< {\kappa(2^n)}}}\mathbb{1}_{A}\left(\sigma^{i}(\ulx)\right)\mathbb{1}_{A}\left(\sigma^{j}(\uly)\right)\right)^2\\&= \sum_{A,B\in\Z^{k_{2^n}}}\sum_{\substack{i_1,i_2<2^n\\j_1,j_2< {\kappa(2^n)}}}\mathbb{1}_{A}\left(\sigma^{i_1}(\ulx)\right)\mathbb{1}_{A}\left(\sigma^{j_1}(\uly)\right)\cdot\mathbb{1}_{B}\left(\sigma^{i_2}(\ulx)\right)\mathbb{1}_{B}\left(\sigma^{j_2}(\uly)\right)\\&= \sum_{A,B\in\Z^{k_{2^n}}}\sum_{\substack{i_1,i_2<2^n\\j_1,j_2< {\kappa(2^n)}}}\mathbb{1}_{\sigma^{-i_1}A}\left(\ulx\right)\mathbb{1}_{\sigma^{-j_1}A}\left(\uly\right)\cdot\mathbb{1}_{\sigma^{-i_2}B}\left(\ulx\right)\mathbb{1}_{\sigma^{-j_2}B}\left(\uly\right)\\&= \sum_{A,B\in\Z^{k_{2^n}}}\sum_{\substack{i_1,i_2<2^n\\j_1,j_2< {\kappa(2^n)}}}\mathbb{1}_{\left(\sigma^{-i_1}A\right)\cap \left(\sigma^{-i_2}B\right)}\left(\ulx\right)\mathbb{1}_{\left(\sigma^{-j_1}A\right)\cap \left(\sigma^{-j_2}B\right)}\left(\uly\right) .
\end{align*}
Now, we obtain that
\begin{align*}
    &\E\left(\mathbb{1}_{\left(\sigma^{-i_1}A\right)\cap \left(\sigma^{-i_2}B\right)}\left(\ulx\right)\mathbb{1}_{\left(\sigma^{-j_1}A\right)\cap \left(\sigma^{-j_2}B\right)}\left(\uly\right)\right)\\&\qquad \qquad\qquad\qquad\qquad\qquad =\int_{\Omega}\int_{\Omega} \mathbb{1}_{\left(\sigma^{-i_1}A\right)\cap \left(\sigma^{-i_2}B\right)}\left(\ulx\right)\mathbb{1}_{\left(\sigma^{-j_1}A\right)\cap \left(\sigma^{-j_2}B\right)}\left(\uly\right)d\mu(\ulx)d\mu(\uly)
    \\&\qquad \qquad\qquad\qquad\qquad\qquad  =\mu\left(\left(\sigma^{-i_1}A\right)\cap \left(\sigma^{-i_2}B\right)\right)\mu\left(\left(\sigma^{-j_1}A\right)\cap \left(\sigma^{-j_2}B\right)\right).
\end{align*}
 Without loss of generality, we assume that $i_1<i_2$ and $j_1<j_2$. Note that the same conclusion can be obtained in all remaining cases. Now, this assumption allows us to use the property of $\mu$-preserving of $\sigma$, yielding
\begin{align}\label{Eq: E(S_n)^2}
    \notag \E\left(\hat{S}_{n,\kappa(n)}^2(\ulx,\uly)\right)&=\E\left(\sum_{A,B\in\Z^{k_{2^n}}}\sum_{\substack{i_1,i_2<2^n\\j_1,j_2< {\kappa(2^n)}}}\mathbb{1}_{\left(\sigma^{-i_1}A\right)\cap \left(\sigma^{-i_2}B\right)}\left(\ulx\right)\mathbb{1}_{\left(\sigma^{-j_1}A\right)\cap \left(\sigma^{-j_2}B\right)}\left(\uly\right)\right)\\&\notag=\sum_{A,B\in\Z^{k_{2^n}}}\sum_{\substack{i_1,i_2<2^n\\j_1,j_2< {\kappa(2^n)}}}\mu\left(\left(\sigma^{-i_1}A\right)\cap \left(\sigma^{-i_2}B\right)\right)\mu\left(\left(\sigma^{-j_1}A\right)\cap \left(\sigma^{-j_2}B\right)\right)
     \\&\notag= \sum_{A,B\in\Z^{k_{2^n}}}\sum_{\substack{i_1,i_2<2^n\\j_1,j_2< {\kappa(2^n)}}}\mu\left(\sigma^{-i_1}\left(A\cap \sigma^{-(i_2-i_1)}B\right)\right)\mu\left(\sigma^{-j_1}\left(A\cap \sigma^{-(j_2-j_1)}B\right)\right)\\&= \sum_{A,B\in\Z^{k_{2^n}}}\sum_{\substack{i_1,i_2<2^n\\j_1,j_2< {\kappa(2^n)}}}\mu\left(A\cap \sigma^{-(i_2-i_1)}B\right)\mu\left(A\cap \sigma^{-(j_2-j_1)}B\right).
\end{align}
Now, let $g_n:=D\log n$, where $D:=\frac{1-\frac{\log 16}{\log \eta}}{\log2}>0$ for some $\eta\in (0,1)$ corresponding to the rate of decay of $\alpha(\cdot)$. According to whether $g_{2^n}+k_{2^n}$ is larger or smaller than the gaps $i_2-i_1$ and $j_2-j_1$, the above series can be decomposed into the following four series,
\begin{align}\label{Eq:sum of 4 diff lnght}
    \notag &\sum_{A,B\in\Z^{k_{2^n}}}\sum_{\substack{i_1,i_2<2^n\\j_1,j_2< {\kappa(2^n)}}}\mu\left(A\cap \sigma^{-(i_2-i_1)}B\right)\mu\left(A\cap \sigma^{-(j_2-j_1)}B\right)\\&\notag    \qquad \qquad \qquad \qquad  =\sum_{A,B\in\Z^{k_{2^n}}}\sum_{\substack{i_1,i_2<2^n\\j_1,j_2< {\kappa(2^n)}\\ i_2-i_1,j_2-j_1>g_{2^n}+k_{2^n}}}\mu\left(A\cap \sigma^{-(i_2-i_1)}B\right)\mu\left(A\cap \sigma^{-(j_2-j_1)}B\right)\\&\notag  \qquad \qquad \qquad \qquad  \quad +\sum_{A,B\in\Z^{k_{2^n}}}\sum_{\substack{i_1,i_2<2^n\\j_1,j_2< {\kappa(2^n)}\\ i_2-i_1,j_2-j_1\le g_{2^n}+k_{2^n}}}\mu\left(A\cap \sigma^{-(i_2-i_1)}B\right)\mu\left(A\cap \sigma^{-(j_2-j_1)}B\right)\\&\notag   \qquad \qquad \qquad \qquad \quad+\sum_{A,B\in\Z^{k_{2^n}}}\sum_{\substack{i_1,i_2<2^n\\j_1,j_2< {\kappa(2^n)}\\ i_2-i_1> g_{2^n}+k_{2^n}\\ j_2-j_1\le g_{2^n}+k_{2^n}}}\mu\left(A\cap \sigma^{-(i_2-i_1)}B\right)\mu\left(A\cap \sigma^{-(j_2-j_1)}B\right)\\&   \qquad \qquad \qquad \qquad \quad +\sum_{A,B\in\Z^{k_{2^n}}}\sum_{\substack{i_1,i_2<2^n\\j_1,j_2< {\kappa(2^n)}\\ i_2-i_1\le g_{2^n}+k_{2^n}\\ j_2-j_1>g_{2^n}+k_{2^n}}}\mu\left(A\cap \sigma^{-(i_2-i_1)}B\right)\mu\left(A\cap \sigma^{-(j_2-j_1)}B\right).
\end{align}
We label the four sums on the right-hand side of the above equation from \textbf{(I)} to \textbf{(IV)}, respectively. We then estimate each term separately, which yields an upper bound for the series on the left-hand side.

Now, we need to use the mixing property. We first assume that we have an $\alpha$-mixing measure \st $\alpha(n)\lesssim \eta^n$ where $\eta\in(0,1)$. For series \textbf{(I)}, since we have $i_2-i_1,j_2-j_1>g_{2^n}+k_{2^n}$, we can apply the $\alpha$-mixing property and obtain the following,
\begin{align}\label{Ineq:I}
   \notag \textbf{(I)}&\le\sum_{A,B\in\Z^{k_{2^n}}}\sum_{\substack{i_1,i_2<2^n\\j_1,j_2< {\kappa(2^n)}\\ i_2-i_1,j_2-j_1>g_{2^n}+k_{2^n}}}\mu\left(A\cap \sigma^{-(i_2-i_1)}B\right)\left(\mu(A)\mu(B)+\alpha(g_{2^n})\right)\\&= \notag\sum_{B\in\Z^{k_{2^n}}}\sum_{\substack{i_1,i_2<2^n\\j_1,j_2< {\kappa(2^n)}\\ i_2-i_1,j_2-j_1>g_{2^n}+k_{2^n}}}\left(\sum_{A\in\Z^{k_{2^n}}}\mu(A)\mu(B)\mu\left(A\cap \sigma^{-(i_2-i_1)}B\right)\right.\\&\notag\left.\qquad\qquad\qquad\qquad\qquad\qquad\qquad\qquad\qquad\qquad\qquad\quad\ +\alpha(g_{2^n})\sum_{A\in\Z^{k_{2^n}}}\mu\left(A\cap \sigma^{-(i_2-i_1)}B\right)\right)\\&\le \notag\sum_{B\in\Z^{k_{2^n}}}\sum_{\substack{i_1,i_2<2^n\\j_1,j_2< {\kappa(2^n)}\\ i_2-i_1,j_2-j_1>g_{2^n}+k_{2^n}}}\left(\sum_{A\in\Z^{k_{2^n}}}\left(\mu(A)^2\mu(B)^2+\mu(A)\mu(B)\alpha(g_{2^n})\right)+\alpha(g_{2^n})\mu\left(B\right)\right)\\&= \notag\sum_{\substack{i_1,i_2<2^n\\j_1,j_2< {\kappa(2^n)}\\ i_2-i_1,j_2-j_1>g_{2^n}+k_{2^n}}}\left(\left(\sum_{B\in\Z^{k_{2^n}}}\sum_{A\in\Z^{k_{2^n}}}\left(\mu(A)^2\mu(B)^2+\mu(A)\mu(B)\alpha(g_{2^n})\right)\right)+\alpha(g_{2^n})\right)\\&=  \notag\sum_{\substack{i_1,i_2<2^n\\j_1,j_2< {\kappa(2^n)}\\ i_2-i_1,j_2-j_1>g_{2^n}+k_{2^n}}} Y_{k_{2^n}}^2+2\alpha(g_{2^n})\le(2^n)^2(\kappa(2^n))^2\left(Y_{k_{2^n}}^2+2\alpha(g_{2^n})\right)\\&=\E\left(\hat{S}_{n,\kappa(n)}\right)^2+2(2^n)^2(\kappa(2^n))^2\alpha(g_{2^n}),
\end{align}
 where the first and second inequalities are obtained by the upper bound of the $\alpha$-mixing property of $\mu$, and in the second inequality we also use $\sigma$-invariance of $\mu$ and the fact that $\Z^{k_{2^n}}$ is a partition of $\Omega$, i.e. $\sum_{A\in\Z^{k_{2^n}}}\mu(A\cap B)=\mu(B)$, and in the second equality we use $\sum_{B\in\Z^{k_{2^n}}}\mu(B)=1$.
 Here, we can similarly show that $$\textbf{(I)}\ge\E\left(\hat{S}_{n,\kappa(n)}\right)^2-2(2^n)^2(\kappa(2^n))^2\alpha(g_{2^n}),$$
 which implies that $|\textbf{(I)}-\E\left(\hat{S}_{n,\kappa(n)}\right)^2|\le2(2^n)^2(\kappa(2^n))^2\alpha(g_{2^n})$, and we will use this upper bound later in \eqref{Eq:up bnd for Sum E-E diff lnght}, where we obtain an upper bound for $\left|\frac{\E\left(\hat{S}_{n,\kappa(n)}^2\right)-\E\left(\hat{S}_{n,\kappa(n)}\right)^2}{\E\left(\hat{S}_{n,\kappa(n)}\right)^2}\right|$.

For \textbf{(II)}, $\alpha$-mixing property cannot be applied since $j_1-i_1,j_2-i_2\le g_{2^n}+k_{2^n}$. Therefore, we obtain the following

\begin{align}\label{Ineq:II}
    \notag \textbf{(II)}&\le\sum_{B\in\Z^{k_{2^n}}}\sum_{\substack{i_1,i_2<2^n\\j_1,j_2< {\kappa(2^n)}\\ i_2-i_1,j_2-j_1\le g_{2^n}+k_{2^n}}}\sum_{A\in\Z^{k_{2^n}}}\mu\left(A\cap \sigma^{-(j_2-j_1)}B\right)\sum_{A\in\Z^{k_{2^n}}}\mu\left(A\cap \sigma^{-(j_2-j_1)}B\right)\\&= \sum_{\substack{i_1,i_2<2^n\\j_1,j_2< {\kappa(2^n)}\\ i_2-i_1,j_2-j_1\le g_{2^n}+k_{2^n}}}\sum_{B\in\Z^{k_{2^n}}}\mu(B)^2\le 2^n\kappa(2^n)\left(g_{2^n}+k_{2^n}\right)^2 Y_{k_{2^n}}    
    = \left(g_{2^n}+k_{2^n}\right)^2\E\left(\hat{S}_{n,\kappa(n)}\right),
\end{align}
where the first inequality follows from $\sum_ia_ib_i\le\sum_ia_i\sum_ib_i$ and in the first equality we use $\sum_{A\in\Z^{k_{2^n}}}\mu(A\cap B)=\mu(B)$ and also $\sigma$-invariance of $\mu$.

Note that, due to the different indices in \textbf{(III)} and \textbf{(IV)}, these two sums are not symmetric. However, if we first derive an upper bound for \textbf{(III)}, then, by appropriately adjusting the index difference, we obtain the upper bound in \textbf{(IV)}. Now, for \textbf{(III)} we can obtain
\begin{align}\label{Ineq:III}
     \notag \textbf{(III)}&\notag\le\sum_{\substack{i_1,i_2<2^n\\j_1,j_2< {\kappa(2^n)}\\ i_2-i_1> g_{2^n}+k_{2^n}\\ j_2-j_1\le g_{2^n}+k_{2^n}}}\left(\sum_{A,B\in\Z^{k_{2^n}}}\mu\left(A\cap \sigma^{-(j_2-j_1)}B\right)\mu(A)\mu(B)\right.\\&\notag\qquad\qquad\qquad\qquad\qquad\qquad\qquad\qquad\qquad\qquad\left.+\sum_{A,B\in\Z^{k_{2^n}}}\mu\left(A\cap \sigma^{-(j_2-j_1)}B\right)\alpha(g_{2^n})\right)\\&\notag=\sum_{\substack{i_1,i_2<2^n\\j_1,j_2< {\kappa(2^n)}\\ i_2-i_1> g_{2^n}+k_{2^n}\\ j_2-j_1\le g_{2^n}+k_{2^n}}}\left(\left(\int_{\Omega}\sum_{A\in\Z^{k_{2^n}}}\mathbb{1}_A(\ulx)\mu(A)\sum_{B\in\Z^{k_{2^n}}}\mathbb{1}_{\sigma^{-(j_2-j_1)}B}(\ulx)\mu(B)d\mu(\ulx)\right)+\alpha(g_{2^n})\right)\\&\notag\le \sum_{\substack{i_1,i_2<2^n\\j_1,j_2< {\kappa(2^n)}\\ i_2-i_1> g_{2^n}+k_{2^n}\\ j_2-j_1\le g_{2^n}+k_{2^n}}}\left(\left(\int_{\Omega}\left(\sum_{A\in\Z^{k_{2^n}}}\mathbb{1}_A(\ulx)\mu(A)\right)^2d\mu(\ulx)\right)^{1/2}\right.\\&\notag\left.\qquad\qquad\qquad\qquad\qquad\qquad\cdot\left(\int_{\Omega}\left(\sum_{B\in\Z^{k_{2^n}}}\mathbb{1}_{\sigma^{-(j_2-j_1)}B}(\ulx)\mu(B)\right)^2d\mu(\ulx)\right)^{1/2}+\alpha(g_{2^n})\right)\\&\notag =\sum_{\substack{i_1,i_2<2^n\\j_1,j_2< {\kappa(2^n)}\\ i_2-i_1> g_{2^n}+k_{2^n}\\ j_2-j_1\le g_{2^n}+k_{2^n}}}\left(\left(\int_{\Omega}\sum_{A\in\Z^{k_{2^n}}}\mathbb{1}_A(\ulx)\mu(A)^2d\mu(\ulx)\right)^{1/2}\right.\\&\notag\left.\qquad\qquad\qquad\qquad\qquad\qquad\cdot\left(\int_{\Omega}\sum_{B\in\Z^{k_{2^n}}}\mathbb{1}_{\sigma^{-(j_2-j_1)}B}(\ulx)\mu(B)^2d\mu(\ulx)\right)^{1/2}+\alpha(g_{2^n})\right)\\&\notag =\sum_{\substack{i_1,i_2<2^n\\j_1,j_2< {\kappa(2^n)}\\ i_2-i_1> g_{2^n}+k_{2^n}\\ j_2-j_1\le g_{2^n}+k_{2^n}}}\left(\left(\sum_{A\in\Z^{k_{2^n}}}\mu(A)^3\right)^{1/2}\left(\sum_{B\in\Z^{k_{2^n}}}\mu(B)^3\right)^{1/2}+\alpha(g_{2^n})\right)\\&\notag =\sum_{\substack{i_1,i_2<2^n\\j_1,j_2< {\kappa(2^n)}\\ i_2-i_1> g_{2^n}+k_{2^n}\\ j_2-j_1\le g_{2^n}+k_{2^n}}}\left(\left(\sum_{A\in\Z^{k_{2^n}}}\mu(A)^3\right)+\alpha(g_{2^n})\right)\\&\notag \le\sum_{\substack{i_1,i_2<2^n\\j_1,j_2< {\kappa(2^n)}\\ i_2-i_1> g_{2^n}+k_{2^n}\\ j_2-j_1\le g_{2^n}+k_{2^n}}}\left(\left(\sum_{A\in\Z^{k_{2^n}}}\mu(A)^2\right)^{3/2}+\alpha(g_{2^n})\right)\\&\notag \le (2^n)^2\kappa(2^n)(g_{2^n}+k_{2^n})\left(\left(\sum_{A\in\Z^{k_{2^n}}}\mu(A)^2\right)^{3/2}+\alpha(g_{2^n})\right)\\&=(2^n)(g_{2^n}+k_{2^n})\left(Y_{k_{2^n}}\right)^{1/2}\E\left(\hat{S}_{n,\kappa(n)}\right)+(2^n)^2\kappa(2^n)(g_{2^n}+k_{2^n})\alpha(g_{2^n}),
\end{align}
where in the first inequality we use the $\alpha$-mixing property of $\mu$, in the first equality we rewrite $\mu\left(A\cap \sigma^{-(j_2-j_1)}B\right)$ as $\int_\Omega\mathbb{1}_{A}(\ulx)\mathbb{1}_{\sigma^{-(j_2-j_1)}B}(\ulx)d\mu(\ulx)$ and also we use the fact that $\A^{k_{2^n}}$ is a partition to obtain $\sum_{A,B\in\Z^{k_{2^n}}}\mu\left(A\cap \sigma^{-(j_2-j_1)}B\right)=1$, the second inequality is obtained by the Cauchy-Schwarz inequality and the third inequality follows from the subadditivity of $x\mapsto x^{2/3}$, which implies the inequality $\left(\sum_{A\in\mathcal{Z}^{k_n}} \mu\left(A\right)^3\right)^{2/3}\le \sum_{A\in\mathcal{Z}^{k_n}} \mu\left(A\right)^2$, and hence $\sum_{A\in\mathcal{Z}^{k_n}} \mu\left(A\right)^3\le \left(\sum_{A\in\mathcal{Z}^{k_n}} \mu\left(A\right)^2\right)^{3/2}$.

By an argument similar to that used in \eqref{Ineq:III}, we obtain the following upper bound for \textbf{(IV)}.
\begin{align}\label{Ineq:IV}
     \textbf{(IV)}\le \kappa\left(2^n\right)\left(g_{2^n}+k_{2^n}\right)\left(Y_{k_{2^n}}\right)^{1/2}\E\left(\hat{S}_{n,\kappa(n)}\right)+\left(\kappa\left(2^n\right)\right)^2 2^n\left(g_{2^n}+k_{2^n}\right)\alpha\left(g_{2^n}\right).
\end{align}
Hence, the sum of the four upper bounds obtained in \eqref{Ineq:I}, \eqref{Ineq:II}, \eqref{Ineq:III} and \eqref{Ineq:IV} is an upper bound for $\E\left(\hat{S}_{n,\kappa(n)}^2\right)$, and consequently, we derive the following upper bound for $\left|\frac{\E\left(\hat{S}_{n,\kappa(n)}^2\right)-\E\left(\hat{S}_{n,\kappa(n)}\right)^2}{\E\left(\hat{S}_{n,\kappa(n)}\right)^2}\right|$,
\begin{align}\label{Eq:up bnd for Sum E-E diff lnght}
&\notag\frac{2\left(2^n\right)^2\left(\kappa\left(2^n\right)\right)^2\alpha\left(g_{2^n}\right)}{\E\left(\hat{S}_{n,\kappa(n)}\right)^2}+\frac{(g_{2^n}+k_{{2^n}})^2\E\left(\hat{S}_{n,\kappa(n)}\right)}{\E\left(\hat{S}_{n,\kappa(n)}\right)^2}+\frac{\left(2^n+\kappa(2^n)\right)(g_{2^n}+k_{{2^n}})\kappa(2^n)2^n\alpha(g_{2^n})}{\E\left(\hat{S}_{n,\kappa(n)}\right)^2}\\&\notag\qquad\qquad\qquad\qquad\qquad\qquad\qquad\qquad\qquad+\frac{\left(2^n+\kappa(2^n)\right)(g_{2^n}+k_{{2^n}})(Y_{k_{{2^n}}})^{1/2}\E\left(\hat{S}_{n,\kappa(n)}\right)}{\E\left(\hat{S}_{n,\kappa(n)}\right)^2}\\&\notag\ \ = \frac{\alpha\left(g_{2^n}\right)2^n\kappa\left(2^n\right)\left(2^{n+1}\kappa\left(2^n\right)+(g_{2^n}+k_{{2^n}})\left(2^n+\kappa(2^n)\right)\right)}{\E\left(\hat{S}_{n,\kappa(n)}\right)^2}+\frac{(g_{2^n}+k_{{2^n}})^2}{\E\left(\hat{S}_{n,\kappa(n)}\right)}\\&\qquad\qquad\qquad\qquad\qquad\qquad\qquad\qquad\qquad\qquad\qquad +\frac{\left(2^n+\kappa(2^n)\right)(g_{2^n}+k_{{2^n}})(Y_{k_{{2^n}}})^{1/2}}{\E\left(\hat{S}_{n,\kappa(n)}\right)},
\end{align}
where the third and fourth summands in the first line are obtained by factoring the upper bounds in \textbf{(III)} and \textbf{(IV)} and the equality is obtained by factoring the first and third summands, which both include $\alpha(g_{2^n})$, resulting in an expression with three summands.

We now show that the above summands are summable. First, the first summand is summable as we have
\begin{align}\label{Ineq:idea of calcul eta}
    &\notag\frac{\alpha\left(g_{2^n}\right)2^n\kappa\left(2^n\right)\left(2^{n+1}\kappa\left(2^n\right)+(g_{2^n}+k_{{2^n}})\left(2^n+\kappa(2^n)\right)\right)}{\E\left(\hat{S}_{n,\kappa(n)}\right)^2}\\&\notag\quad\lesssim\frac{\eta^{nD\log2}2^{2n}\left(2^{2n+1}+\left(n\log2\right)2^{n+1}\right)}{\E\left(\hat{S}_{n,\kappa(n)}\right)^2}=\frac{ 2(16)^n\eta^{nD\log2}+2\eta^{nD\log2}8^{n}\left(n\log2\right)}{\E\left(\hat{S}_{n,\kappa(n)}\right)^2}\\&\notag\quad\lesssim \frac{16^n\eta^{nD\log2}+\eta^{nD\log2}8^{n}\left(n\log2\right)}{\left(n\log2\right)^{8+2\eps}}
   =\frac{(16\eta^{D\log2})^n}{(n\log2)^{8+2\eps}}+\frac{(8\eta^{D\log2})^n}{(n\log2)^{7+2\eps}}\\&\notag\quad\le\frac{2(16\eta^{D\log2})^n}{(n\log2)^{7+2\eps}}=\frac{2\left(16\eta^{\left(\frac{1-\frac{\log 16}{\log \eta}}{\log2}\right)\log2}\right)^n}{\left(n\log 2\right)^{7+2\eps}}=\frac{2\left(\frac{16\eta}{\eta^{\frac{\log 16}{\log \eta}}}\right)^n}{\left(n\log 3\right)^{7+2\eps}}=\frac{2\left(\frac{16\eta}{e^{\log\left(\eta^{\frac{\log 16}{\log \eta}}\right)}}\right)^n}{\left(n\log 2\right)^{7+2\eps}}\\&\quad=\frac{2\left(\frac{16\eta}{e^{\log\left(16\right)}}\right)^n}{\left(n\log 2\right)^{7+2\eps}}=\frac{2\eta^n}{\left(n\log 2\right)^{7+2\eps}},
\end{align}
where in the first estimate, we use assumptions $\alpha(n)\lesssim  \eta^n$, $\kappa(n)\lesssim n$ and $k_n\lesssim \log n$, and in the second estimate, we use $\E\left(\hat{S}_{n,\kappa(n)}\right)^2\gtrsim\left(\kappa(n)^2(Y_{k_{n}})\right)^2\gtrsim (\log n)^{8+2\eps}$, by \eqref{comput E}. Since $\eta\in(0,1)$, this term is summable. This highlights the role of exponential decay of $\alpha(\cdot)$, a polynomial decay is insufficient to offset the term $2^n$ appearing in the numerator in the second inequality and therefore does not yield summability.

The second summand in \eqref{Eq:up bnd for Sum E-E diff lnght} is summable as we have
\begin{align}\label{Ineq:II' in alpha mix diff lngth}
    \frac{(g_{2^n}+k_{{2^n}})^2}{\E\left(\hat{S}_{n,\kappa(n)}\right)}\lesssim\frac{(n\log 2)^2+(n\log 2)^2+2(n\log2)^2}{\E\left(\hat{S}_{n,\kappa(n)}\right)}\lesssim\frac{(n\log2)^2}{(n\log2)^{4+\eps}}=\frac{1}{(n\log2)^{2+\eps}},
\end{align}
 where in the first estimate, we use assumptions $k_n\lesssim \log n$, $g_n=D\log n$, and in the second estimate we use $\E\left(\hat{S}_{n,\kappa(n)}\right)\gtrsim\kappa(n)^2(Y_{k_{n}})$ by \eqref{comput E}, and then the assumption $\kappa(n)^2(Y_{k_{n}})\gtrsim (\log n)^{4+\eps}$.

Finally, the last summand in \eqref{Eq:up bnd for Sum E-E diff lnght} is summable as we have
\begin{align}\label{Ineq:III' in alpha mix diff lngth}
    \notag\frac{\left(2^n+\kappa(2^n)\right)(g_{2^n}+k_{{2^n}})(Y_{k_{{2^n}}})^{1/2}}{\E\left(\hat{S}_{n,\kappa(n)}\right)}&= \frac{(g_{2^n}+k_{{2^n}})}{{\kappa(2^n)}(Y_{k_{2^n}})^{1/2}}+\frac{(g_{2^n}+k_{{2^n}})}{{2^n}(Y_{k_{2^n}})^{1/2}} \lesssim \frac{(g_{2^n}+k_{{2^n}})}{{\kappa(2^n)}(Y_{k_{2^n}})^{1/2}}\\&
    \lesssim \frac{\left(n\log2+n\log2\right)}{(n\log2)^{2+\frac{\eps}{2}}}=\frac{1}{(n\log2)^{1+\frac{\eps}{2}}},
\end{align}
where the first equality is obtained by $\E\left(\hat{S}_{n,\kappa(n)}(\ulx,\uly)\right)=2^n {\kappa(2^n)} Y_{k_{2^{n}}}$ in \eqref{comput E}, in the first estimate we use $\kappa(n)\lesssim n$, and we use the fact that ${\kappa(n)}(Y_{k_{n}})^{1/2}=\left({\kappa(n)^2}Y_{k_{n}}\right)^{1/2}$, which by the assumption $\kappa(n)^2(Y_{k_{n}})\gtrsim (\log n)^{4+\eps}$, we obtain the second estimate. Note that the choice of the exponent $4+\eps$ in the condition $\kappa(n)^2(Y_{k_{n}})\gtrsim (\log n)^{4+\eps}$ is due to the summability of this expression.





Hence, $\sum_{n=1}^\infty\frac{\E\left(\hat{S}_{n,\kappa(n)}^2\right)-\E\left(\hat{S}_{n,\kappa(n)}\right)^2}{\E\left(\hat{S}_{n,\kappa(n)}\right)^2}<\infty$, which implies $(\mu\times\mu)\left(\liminf_n F_{n,\kappa(n)}\right)=1$ with an $\alpha$-mixing measure. 

 Note that using the subsequence $(2^n)_n$ in the definition of $\hat{S}_{n,\kappa(n)}$, as we have seen, makes the conclusion easier to obtain.

If we consider a $\psi$-mixing measure, we need to obtain an upper bound for the terms $\textbf{(I)}$ to $\textbf{(IV)}$ in \eqref{Eq:sum of 4 diff lnght} under this assumption. Since the upper bound for $\textbf{(II)}$ was derived without using the mixing property, it can also be applied in this case. Moreover, due to the slight difference between the upper bounds for $\textbf{(III)}$ and $\textbf{(IV)}$, we only need the upper bound for $\textbf{(III)}$, and then, by appropriately adjusting the index difference, we obtain the upper bound in \textbf{(IV)}. Omitting the steps already established in the derivation of upper bounds for terms $\textbf{(I)}$ to $\textbf{(IV)}$ under the $\alpha$-mixing measure, which apply analogously in the $\psi$-mixing setting, we have

\begin{align}\label{ineq:I for psi}
    \notag \textbf{(I)}&= \sum_{A,B\in\Z^{k_{2^n}}}\sum_{\substack{i_1,i_2<2^n\\j_1,j_2< {\kappa(2^n)}\\ i_2-i_1,j_2-j_1>g_{2^n}+k_{2^n}}}\mu\left(A\cap \sigma^{-(i_2-i_1)}B\right)\mu\left(A\cap \sigma^{-(j_2-j_1)}B\right)\\&\notag\le\left(1+\psi(g_{2^n})\right)^2\sum_{A,B\in\Z^{k_{2^n}}}\sum_{\substack{i_1,i_2<2^n\\j_1,j_2< {\kappa(2^n)}\\ i_2-i_1,j_2-j_1>g_{2^n}+k_{2^n}}}\mu(A)^2\mu(B)^2\\&\le \left(1+\psi(g_{2^n})\right)^2\kappa(2^n)^2 2^{2n}Y_{k_{2^n}}^2=\left(1+\psi(g_{2^n})\right)^2\E\left(\hat{S}_{n,\kappa(n)}\right)^2,
\end{align}
where in the first inequality, we used the upper bound of the $\psi$-mixing property. Note that the lower bound $\textbf{(I)}\ge\left(1-\psi(g_{2^n})\right)^2\E\left(\hat{S}_{n,\kappa(n)}\right)^2$ can be obtained similarly and does not affect the final result. Furthermore, for \textbf{(III)}, with the same arguments as \eqref{Ineq:III}, we have 
\begin{align}\label{ineq:III for psi}
    \notag\textbf{(III)}&=\sum_{A,B\in\Z^{k_{2^n}}}\sum_{\substack{i_1,i_2<2^n\\j_1,j_2< {\kappa(2^n)}\\ i_2-i_1> g_{2^n}+k_{2^n}\\ j_2-j_1\le g_{2^n}+k_{2^n}}}\mu\left(A\cap \sigma^{-(i_2-i_1)}B\right)\mu\left(A\cap \sigma^{-(j_2-j_1)}B\right)\\&\notag\le \left(1+\psi(g_{2^n})\right)\sum_{\substack{i_1,i_2<2^n\\j_1,j_2< {\kappa(2^n)}\\ i_2-i_1> g_{2^n}+k_{2^n}\\ j_2-j_1\le g_{2^n}+k_{2^n}}}\left(\sum_{A,B\in\Z^{k_{2^n}}}\mu(A)\mu(B)\mu\left(A\cap \sigma^{-(j_2-j_1)}B\right)\right)\\&\le\left(1+\psi(g_{2^n})\right)(2^n)(g_{2^n}+k_{2^n})\left(Y_{k_{2^n}}\right)^{1/2}\E\left(\hat{S}_{n,\kappa(n)}\right),
\end{align}
where the first inequality is obtained by the upper bound of $\psi$-mixing.

Taking into account the difference between the indices of \textbf{(III)} and \textbf{(IV)}, the bound obtained for \textbf{(III)} can be adapted to \textbf{(IV)} as follows.

\begin{align}\label{ineq:IV for psi}
    \notag\textbf{(IV)}&=\sum_{A,B\in\Z^{k_{2^n}}}\sum_{\substack{i_1,i_2<2^n\\j_1,j_2< {\kappa(2^n)}\\ i_2-i_1\le g_{2^n}+k_{2^n}\\ j_2-j_1>g_{2^n}+k_{2^n}}}\mu\left(A\cap \sigma^{-(i_2-i_1)}B\right)\mu\left(A\cap \sigma^{-(j_2-j_1)}B\right)\\&\le \left(1+\psi(g_{2^n})\right)\kappa(2^n)(g_{2^n}+k_{2^n})\left(Y_{k_{2^n}}\right)^{1/2}\E\left(\hat{S}_{n,\kappa(n)}\right).
\end{align}
Now, using the summation of upper bounds obtained in \eqref{ineq:I for psi}, \eqref{Ineq:II}, \eqref{ineq:III for psi}, and \eqref{ineq:IV for psi}, which is an upper bound for $\E\left(\hat{S}_{n,\kappa(n)}\right)$, we obtain the following upper bound for $\frac{\E\left(\hat{S}_{n,\kappa(n)}^2\right)-\E\left(\hat{S}_{n,\kappa(n)}\right)^2}{\E\left(\hat{S}_{n,\kappa(n)}\right)^2}$, in the case our measure is $\psi$-mixing,
\begin{align}\label{Ineq: sum of four upr bnd for psi}
    \notag&\frac{ (\left(1+\psi\left(g_{2^n}\right)\right)^2-1)\E\left(\hat{S}_{n,\kappa(n)}\right)^2}{\E\left(\hat{S}_{n,\kappa(n)}\right)^2}+\frac{(g_{2^n}+k_{2^n})^2\E\left(\hat{S}_{n,\kappa(n)}\right)}{\E\left(\hat{S}_{n,\kappa(n)}\right)^2}\\&\qquad\qquad\qquad\qquad\qquad\qquad\qquad +\frac{(2^n+\kappa(2^n))\left(1+\psi(g_{2^n})\right)(g_{2^n}+k_{2^n})(Y_{k_{2^n}})^{1/2}\E\left(\hat{S}_{n,\kappa(n)}\right)}{\E\left(\hat{S}_{n,\kappa(n)}\right)^2}.
\end{align}

The goal is to show that \eqref{Ineq: sum of four upr bnd for psi} is summable. Note that at this point, the rate of decay of $\psi(\cdot)$ is important, since the summability of the first summand depends on it. We first consider the rate of decay of $\psi(\cdot)$ is $\psi(n)\lesssim n^{-\beta}$ for some constant $\beta>1$, while assuming $\kappa(n)^2\left(Y_{k_{{n}}}\right)\gtrsim (\log n)^{4+\eps}$ and $g_n$ is defined as before. In this case, since $\beta>1$, the first summand is summable as we have 
$$\frac{ (\left(1+\psi\left(g_{2^n}\right)\right)^2-1)\E\left(\hat{S}_{n,\kappa(n)}\right)^2}{\E\left(\hat{S}_{n,\kappa(n)}\right)^2}=\psi\left(g_{2^n}\right)^2+2\psi\left(g_{2^n}\right)\lesssim \left(n\log2\right)^{-2\beta}+\left(n\log2\right)^{-\beta}.$$
The summability of the second term was established in \eqref{Ineq:II' in alpha mix diff lngth}, as we assumed the same $g_n$ and $\kappa(n)^2\left(Y_{k_{{n}}}\right)\gtrsim (\log n)^{4+\eps}$. It remains only to show the summability of the third summand in \eqref{Ineq: sum of four upr bnd for psi}, which completes the proof. Using the same arguments as in \eqref{Ineq:III' in alpha mix diff lngth}, we have

\begin{align}\label{Ineq:thrd term for psi(1)}
    \notag&\frac{(2^n+\kappa(2^n))\left(1+\psi(g_{2^n})\right)(g_{2^n}+k_{2^n})(Y_{k_{2^{n}}})^{1/2}}{\E\left(\hat{S}_{n,\kappa(n)}\right)}\\&\qquad\notag= \frac{\left(1+\psi(g_{2^n})\right)(g_{2^n}+k_{2^{n}})}{{\kappa(2^n)}(Y_{k_{2^{n}}})^{1/2}}+\frac{\left(1+\psi(g_{2^n})\right)(g_{2^n}+k_{2^{n}})}{{2^n}(Y_{k_{2^{n}}})^{1/2}}\lesssim \frac{\left(1+\psi(g_{2^n})\right)(g_{2^n}+k_{2^{n}})}{{\kappa(2^n)}(Y_{k_{2^{n}}})^{1/2}} \\&\qquad\lesssim \frac{\left(1+\psi(g_{2^n})\right)\left(n\log2+n\log2\right)}{(n\log2)^{2+\frac{\eps}{2}}}=\frac{2\left(1+\psi(g_{2^n})\right)}{(n\log2)^{1+\frac{\eps}{2}}},
\end{align}
which is summable.

Now consider $\mu$ as $\psi$-mixing \st $\psi(n)\lesssim n^{-\beta}$ for some constant $\beta\in(0,1]$, where we assumed that $\kappa(n)^2\left(Y_{k_{{n}}}\right)\gtrsim (\log n)^{4+\frac{2}{\beta}+\eps}$. In this case, we redefine $g_n$ as $g_n:=C\left(\log n\right)^{\frac{1}{\beta}+1}$, for some constant $C>0$. To show that \eqref{Ineq: sum of four upr bnd for psi} is summable, we observe that the first summand in \eqref{Ineq: sum of four upr bnd for psi} is summable, as we have
$$\frac{ (\left(1+\psi\left(g_{2^n}\right)\right)^2-1)\E\left(\hat{S}_{n,\kappa(n)}\right)^2}{\E\left(\hat{S}_{n,\kappa(n)}\right)^2}=\psi\left(g_{2^n}\right)^2+2\psi\left(g_{2^n}\right)\lesssim \left(n\log2\right)^{-2(1+\beta)}+\left(n\log2\right)^{-(1+\beta)}.$$

To establish the summability of the second summand, we have
\begin{align*}
    \frac{(g_{2^n}+k_{2^n})^2\E\left(\hat{S}_{n,\kappa(n)}\right)}{\E\left(\hat{S}_{n,\kappa(n)}\right)^2}&\lesssim\frac{(n\log 2)^{\frac{2}{\beta}+2}+(n\log 2)^2+2(n\log 2)^{\frac{1}{\beta}+2}}{\E\left(\hat{S}_{n,\kappa(n)}\right)}\lesssim\frac{(n\log2)^{\frac{2}{\beta}+2}}{(n\log2)^{4+\frac{2}{\beta}+\eps}}\\&=\frac{1}{(n\log2)^{2+\eps}},
\end{align*}

that is summable, where in the second estimate we use $\kappa(n)^2\left(Y_{k_{{n}}}\right)\gtrsim (\log n)^{4+\frac{2}{\beta}+\eps}$.

Finally, the last summand in \eqref{Ineq: sum of four upr bnd for psi} with the same arguments  used in \eqref{Ineq:thrd term for psi(1)}, we have

\begin{align*}
     \frac{(2^n+\kappa(2^n))\left(1+\psi(g_{2^n})\right)(g_{2^n}+k_{2^n})(Y_{k_{2^{n}}})^{1/2}}{\E\left(\hat{S}_{n,\kappa(n)}\right)}&\lesssim \frac{\left(1+\psi(g_{2^n})\right)(g_{2^n}+k_{2^{n}})}{{\kappa(2^n)}(Y_{k_{2^{n}}})^{1/2}}\\& \lesssim \frac{\left(1+\psi(g_{2^n})\right)(n\log2)^{\frac{1}{\beta}+1}}{(n\log2)^{2+\frac{1}{\beta}+\frac{\eps}{2}}}=\frac{\left(1+\psi(g_{2^n})\right)}{(n\log2)^{1+\frac{\eps}{2}}}.
\end{align*}

  So, for a $\psi$-mixing measure with $\psi(n)\lesssim n^{-\beta}$ for some constant $\beta>1$ with condition $\kappa(n)^2\left(Y_{k_{{n}}}\right)\gtrsim (\log n)^{4+\eps}$ or for $\psi(n)\lesssim n^{-\beta}$ where $\beta\in(0,1]$ with condition $\kappa(n)^2\left(Y_{k_{{n}}}\right)\gtrsim (\log n)^{4+\frac{2}{\beta}+\eps}$, we also have $(\mu\times\mu)\left(\liminf_n F_{n,\kappa(n)}\right)=1$.
\end{proof}

\begin{proof}[ Proof of Theorem \ref{Theorem: Main for diff lngth}  \textbf{Full measure case (b)}]   
   In this part of the proof, our goal is to prove $\left(\mu\times\mu\right)\left(\limsup_n F_{n,\kappa(n)}\right)=1$. Let $(k_n)_n$ be a sequence of positive integers \st $k_n\lesssim\log n$, and $\kappa(n)\lesssim n$. We use the same $\hat{S}_{n,\kappa(n)}(\ulx,\uly)$ as part (a).
   
   To prove $\left(\mu\times\mu\right)\left(\limsup_n F_{n,\kappa(n)}\right)=1$, it suffices to verify the condition $\E\left(\frac{\hat{S}_{n,\kappa(n)}}{\E\left(\hat{S}_{n,\kappa(n)}\right)}-1\right)^2\to 0$ where $\E\left(\hat{S}_{n,\kappa(n)}(\ulx,\uly)\right)\to \infty$. This is because, in that case, there exists a subsequence $(n_m)_m$ \st $\left(\frac{\hat{S}_{n_{m},\kappa(n_{m})}}{\E\left(\hat{S}_{n_{m},\kappa(n_{m})}\right)}-1\right)^2\to 0$, and consequently $\frac{\hat{S}_{n_{m},\kappa(n_{m})}}{\E\left(\hat{S}_{n_{m},\kappa(n_{m})}\right)}\to 1$ a.s., therefore, if we have $\E\left(\hat{S}_{n_{m},\kappa(n_{m})}\right)\to \infty$, then $\hat{S}_{n_{m},\kappa(n_{m})}\to \infty$ as $m\to\infty$, which means that $\left(\ulx,\uly\right)\in\limsup_n F_{n,\kappa(n)}$. Hence, it remains to prove that firstly $\E\left(\hat{S}_{n,\kappa(n)}(\ulx,\uly)\right)\to \infty$ and secondly, $\E\left(\frac{\hat{S}_{n,\kappa(n)}}{\E\left(\hat{S}_{n,\kappa(n)}\right)}-1\right)^2\to 0$. 

First, regarding $\E\left(\frac{\hat{S}_{n,\kappa(n)}}{\E\left(\hat{S}_{n,\kappa(n)}\right)}-1\right)^2\to 0$, as we use the same definition of $\hat{S}_{n,\kappa(n)}$, we have the same upper bound as \eqref{Eq:up bnd for Sum E-E diff lnght} for this term in the $\alpha$-mixing setting. To show that this upper bound tends to 0, we now consider each of its three terms separately. Inequality \eqref{Ineq:idea of calcul eta} can still be used in this case and shows that we still require an exponential rate of decay for $\alpha(\cdot)$. In inequality \eqref{Ineq:II' in alpha mix diff lngth}, the condition $\kappa(n)^2Y_{k_n}\gtrsim\left(\log n\right)^{2+\eps}$ specifies the condition under which the corresponding expression tends to 0. Inequality \eqref{Ineq:III' in alpha mix diff lngth} also tends to 0 by this condition. 

Now, if we consider $\psi$-mixing measure, we obtain the upper bound \eqref{Ineq: sum of four upr bnd for psi} for the expression $\E\left(\frac{\hat{S}_{n,\kappa(n)}}{\E\left(\hat{S}_{n,\kappa(n)}\right)}-1\right)^2$. In this case, the first term in this bound tends to 0 for any rate of decay of $\psi(\cdot)$, while the other two terms also tend to 0 provided that $\kappa(n)^2Y_{k_n}\gtrsim\left(\log n\right)^{2+\eps}$. 

Note that $\E\left(\hat{S}_{n,\kappa(n)}(\ulx,\uly)\right)\to \infty$ which obtained in \eqref{comput E} remains valid under the condition $\kappa(n)^2Y_{k_n}\gtrsim\left(\log n\right)^{2+\eps}$. Therefore, under these weaker conditions compared with Theorem \ref{Theorem: Main for diff lngth} [Full measure case] (a), we obtain $\left(\mu\times\mu\right)\left(\limsup_n F_{n,\kappa(n)}\right)=1$. Hence, the proof of the theorem is complete.
\end{proof}

We now proceed to the proof of Corollary \ref{Cor1}.

\begin{proof}[Proof of Corollary \ref{Cor1}] 
By Theorem \ref{Theorem: Main for diff lngth} Full measure case (a), we know that if $\kappa(n)\lesssim n$ and $\mu$ is either exponentially $\alpha$-mixing or polynomially $\psi$-mixing then for $\left(\mu\times\mu\right)$-almost every $(\ulx,\uly)\in\Omega^2$, we have $M_{n,\kappa(n)}(\ulx,\uly)<k_n$, for all sequences $k_n$ satisfying in condition $\kappa(n)^2(Y_{k_{n}})\gtrsim (\log n)^{b}$, for some $b>0$ which depends on the decay rate of mixing. In particular, for $k_n$ satisfying $\kappa(n)^2(Y_{k_{n}})= (\log n)^{b}$ for some $b>0$, which can in fact be expressed, using the definition of R\'enyi entropy (defined in \eqref{Def:Renyui Ent}), as 
\begin{equation}\label{Eq:calcul in prf Corl}
    H_2\pm\mathcal{E}_n=\frac{-\log Y_{k_n}}{k_n}=\frac{-\log\left(\frac{(\log n)^b}{\kappa(n)^2}\right)}{k_n},
\end{equation}
where the error term $\mathcal{E}_n$ tends to 0 as $n\to\infty$. So, we can rewrite \eqref{Eq:calcul in prf Corl} as follows 
\begin{equation*}
        k_n=\frac{1}{ H_2\pm\mathcal{E}_n}\left(\log\kappa(n)^2-b\log\log n\right).
\end{equation*}
Now, we have 
\begin{equation}\label{Eq:calcul in prf Corl2}
    M_{n,\kappa(n)}(\ulx,\uly)<\frac{1}{ H_2\pm\mathcal{E}_n}\left(\log\kappa(n)^2-b\log\log n\right),
\end{equation}
    and by assumption $\log\log n=o(\log\kappa(n))$, taking the limit on both sides of \eqref{Eq:calcul in prf Corl2} yields 
$$  \lim_{n\to +\infty}\frac{M_{n,\kappa(n)}(\ulx,\uly)}{\log \kappa(n)}<\frac{2}{H_2}.$$
On the other hand, by Theorem \ref{Theorem: Main for diff lngth} Null case, under condition $n\kappa(n)Y_{k_n}\to 0$ on sequence $k_n$, for $\left(\mu\times\mu\right)$-almost every $(\ulx,\uly)\in\Omega^2$, we have $M_{n,\kappa(n)}(\ulx,\uly)\ge k_n$. In particular, consider $k_n$ \st $n\kappa(n)Y_{k_n}=\pm\mathcal{E}_n'$, for some error term $\mathcal{E}_n'$ tends to 0 as $n\to\infty$. Then, by using the definition of R\'enyi entropy, we have 
$$    H_2\pm\mathcal{E}_n=\frac{-\log Y_{k_n}}{k_n}=\frac{-\log\left(\frac{\mathcal{E}_n'}{n\kappa(n)}\right)}{k_n}.$$
Consequently, we obtain 
$$    M_{n,\kappa(n)}(\ulx,\uly)\ge\frac{1}{ H_2\pm\mathcal{E}_n}\left(\log n\kappa(n)-\log \mathcal{E}_n'\right)\gtrsim\frac{1}{ H_2\pm\mathcal{E}_n}\left(\log \kappa(n)^2-\log \mathcal{E}_n'\right),$$
where in the estimate we used $\kappa(n)\lesssim n$. Finally, taking the limit, we obtain
$$  \lim_{n\to +\infty}\frac{M_{n,\kappa(n)}(\ulx,\uly)}{\log \kappa(n)}\ge\frac{2}{H_2}.$$
Hence, the proof of Corollary \ref{Cor1} is complete.
\end{proof}

\section{Proof of Theorem of orbit closeness of one point}\label{Sec: proof of single point}

In this section, we prove Theorem \ref{Th:main for single}. We note that in the following proofs, we use the analogous arguments and methods as in the proof of \cite[Theorem 2.17]{KKPT}.

\begin{proof}[ Proof of Theorem \ref{Th:main for single} {\textbf{Null case (1)}}]
  Let $(\Omega,\sigma,\mu)$ be a countable Markov shift. Let $(k_n)_n$ be a sequence of positive integers \st $k_n\lesssim\log n$. We consider $\gamma\in\left(0,\frac{1}{2}\right)$ and denote $L_n^{\gamma}:=[0,\gamma2^n)$ and $R_n^{\gamma}:=[(1-\gamma)2^n,2^n)$, then we define the following counting map,
  \begin{align}\label{Def:Q_n}
      Q_n(\ulx):=\sum_{A\in\Z^{k_{2^n}}}\sum_{\substack{ i\in L_n^{\gamma}\\j\in R_n^{\gamma}}} \mathbb{1}_{A}\left(\sigma^i\ulx\right)\mathbb{1}_{A}\left(\sigma^j\ulx\right),
  \end{align}
which counts the total number of substrings of point $\ulx\in\Omega$ that have the same $k_{2^n}$ component. If $\E(Q_n(\ulx))\to 0$, then since $Q_n(\ulx)\ge0$, there is a subsequence $({n_k})_k$ \st $Q_{n_k}\to0$ a.s., and since this map is integer-valued, we have $Q_{n_k}=0$ a.s. for all sufficiently large $k$, which means $\ulx\notin\liminf_n G_{n}$. So, we only need to show that $\E(Q_{n})\to 0$, then $\mu(\liminf_n G_n)=0$. First, assume that $\mu$ is $\phi$-mixing \st $\phi(n)\lesssim\zeta^n$, and let $g_n=D'\log n$ where $D':=\frac{1-\frac{\log 4}{\log \zeta}}{\log2}>0$ for some $\zeta\in (0,1)$ corresponding to the rate of decay of $\phi(\cdot)$. Then we have
\begin{align}\label{Eq:E(Q_n(x))}
   \notag \E(Q_n)&=\sum_{A\in\Z^{k_{2^n}}}\sum_{\substack{ i\in L_n^{\gamma}\\j\in R_n^{\gamma}}} \int \mathbb{1}_{A}\left(\sigma^i\ulx\right)\mathbb{1}_{A}\left(\sigma^j\ulx\right)d\mu(\ulx)=\sum_{A\in\Z^{k_{2^n}}}\sum_{\substack{ i\in L_n^{\gamma}\\j\in R_n^{\gamma}}} \mu\left(\sigma^{-i}(A)\cap \sigma^{-j}(A)\right)\\&\notag=\sum_{\substack{ i\in L_n^{\gamma}\\j\in R_n^{\gamma}}} \sum_{A\in\Z^{k_{2^n}}}\mu\left(A\cap \sigma^{-(j-i)}(A)\right)=\sum_{\substack{ i\in L_n^{\gamma}\\j\in R_n^{\gamma}}} \sum_{A\in\Z^{k_{2^n}}} \left(\mu(A)^2+\mathcal{E}_n(A)\right)\\&=\gamma^22^{2n}Y_{k_{2^n}}+\sum_{\substack{ i\in L_n^{\gamma}\\j\in R_n^{\gamma}}} \sum_{A\in\Z^{k_{2^n}}}\mathcal{E}_n(A)=\gamma^22^{2n}Y_{k_{2^n}}+\gamma^22^{2n}\sum_{A\in\Z^{k_{2^n}}}\mathcal{E}_n(A),
\end{align}
 where in the third equality we use $\sigma$-invariance of $\mu$, and $\mathcal{E}_n(A)$ denotes the error that we can bound by $\pm\mu(A)\phi(g_{2^n})$ using the mixing property. Note that the reason for using the subsequence $(2^n)_n$ in the definition of $Q_n$ is that it creates the following separation,
 \begin{equation}\label{Reason for using 2^n}
     |j-i|>2^n-2\gamma2^n>g_{2^n}+k_{2^n}=C'n,
 \end{equation}
for some constant $C'>0$, where the second inequality is obtained for large enough $n$. Then, the mixing condition is satisfied for large enough $n$, which allows us to write the last line in \eqref{Eq:E(Q_n(x))}. Hence, the second term in \eqref{Eq:E(Q_n(x))} is bounded by \begin{align}\label{Ineq: err of phi}
\notag\left|\gamma^22^{2n}\sum_{A\in\Z^{k_{2^n}}}\mathcal{E}_n(A)\right|&\le\gamma^22^{2n} \sum_{A\in\Z^{k_{2^n}}}\mu(A)\phi(g_{2^n})\le C\gamma^22^{2n}\zeta^{nD'\log2}= C\gamma^2 \left(4\zeta^{\frac{1-\frac{\log 4}{\log \zeta}}{\log2}\log2}\right)^n\\&= C\gamma^2\zeta^n,\end{align} for some constant $C>0$, which tends to 0 as in the second inequality we use the exponential rate of decay of $\phi$, where $D'=\frac{1-\frac{\log 4}{\log \zeta}}{\log2}$ and to see how the last equality is obtain, see the same calculation in \eqref{Ineq:idea of calcul eta}. The first summand in \eqref{Eq:E(Q_n(x))} vanish by the assumption $n^2 Y_{k_n}\to0$.  Hence, $\E(Q_n)\to0$ as $n\to\infty$, and we conclude $\mu(\liminf_n G_n)=0$ for a system with a $\phi$-mixing measure.

If we have a $\psi$-mixing measure, by the same arguments as in \eqref{Eq:E(Q_n(x))}, we have
\begin{align}\label{E(Q_n) for psi}
  \notag  \E(Q_n)&=\sum_{\substack{ i\in L_n^{\gamma}\\j\in R_n^{\gamma}}} \sum_{A\in\Z^{k_{2^n}}}\mu\left(A\cap \sigma^{-(j-i)}(A)\right)=\sum_{\substack{ i\in L_n^{\gamma}\\j\in R_n^{\gamma}}} \sum_{A\in\Z^{k_{2^n}}} \left(\mu(A)^2+\mathcal{E}'_n(A)\right)\\&=\gamma^22^{2n}Y_{k_{2^n}}+\sum_{\substack{ i\in L_n^{\gamma}\\j\in R_n^{\gamma}}} \sum_{A\in\Z^{k_{2^n}}}\mathcal{E}'_n(A)=\gamma^22^{2n}Y_{k_{2^n}}+\gamma^22^{2n}\sum_{A\in\Z^{k_{2^n}}}\mathcal{E}'_n(A),
\end{align}
 where the term $\mathcal{E}'_n(A)$ is obtained by the mixing property and can be bounded by $\pm\mu(A)^2\psi(g_{2^n})$. Hence, the last summand in \eqref{E(Q_n) for psi} is bounded as follows,
 \begin{align}\label{Ineq;err of psi}
     \left| \gamma^22^{2n}\sum_{A\in\Z^{k_{2^n}}}\mathcal{E}'_n(A)\right|\le \gamma^22^{2n}\sum_{A\in\Z^{k_{2^n}}}\mu(A)^2\psi(g_{2^n})=\gamma^22^{2n}Y_{k_{2^n}}\psi(g_{2^n}).
 \end{align}
 Since we assumed $n^2 Y_{k_n}\to0$, the rate of decay of $\psi$ plays no role, and both summands in \eqref{E(Q_n) for psi} tend to 0, and we obtain the result for any $\psi$-mixing measure.

Hence, for a system equipped with a $\psi$-mixing measure, we have $\E(Q_n)\to0$ as $n\to\infty$, which conclude that $\mu(\liminf_n G_n)=0$.
\end{proof}
Before proving part {\textbf{Null case (2)}} of Theorem \ref{Th:main for single}, we need the following lemma.

\begin{lemma}\label{Lemma: Aux Ser}
    \cite[Proposition 10.1]{HKKP} Suppose $(c_n)_n$ has $c_n\ge c_{n+1}>0$ and $a>1$. Then $$\sum_{n=1}^\infty c_n<\infty\iff \sum_{k=1}^\infty a^k c_{\lfloor a^k\rfloor}<\infty.$$
\end{lemma}

\begin{proof}[ Proof of Theorem \ref{Th:main for single} {\textbf{Null case (2)}}]
Let $(k_n)_n$ be a sequence of positive integers \st $k_n\lesssim\log n$. Here, we use the counting map $Q_n(\ulx)=\sum_{A\in\Z^{k_{2^n}}}\sum_{\substack{ i\in L_n^{\gamma}\\j\in R_n^{\gamma}}} \mathbb{1}_{A}\left(\sigma^i\ulx\right)\mathbb{1}_{A}\left(\sigma^j\ulx\right)$,  introduced in \eqref{Def:Q_n}, for some $\gamma\in\left(0,\frac{1}{2}\right)$ where $L_n^{\gamma}=[0,\gamma2^n)$ and $R_n^{\gamma}=[(1-\gamma)2^n,2^n)$, and define the following function
$$Q(\ulx):=\sum_{n=0}^{\infty}Q_{n}(\ulx).$$
Since our goal is to show that $\mu\left(\limsup G_{n}\right)=0$, we show that a.s. $\ulx\notin \limsup G_{n}$, and this is equivalent to showing that a.s. $Q_{n}(\ulx)=0$ for all sufficiently large $n$, since observe that, by the definition of $Q_{n}$ and the choice of the increasing sequence $(k_n)_n$, $Q_{n}=0$ implies $x\notin G_{2^{n-1}+l}$ for all $l\in\left\{0,1,\ldots,2^{n}-2^{n-1}\right\}$. As $Q_{n}$ are integer-valued, showing $Q(\ulx)<\infty$ a.s., means $Q_{n}=0$ for all but finitely many $n\in\N$. To show that $Q(\ulx)<\infty$ a.s., it suffices to prove that $\E(Q)<\infty$. Therefore, it remains to prove that $\E(Q)<\infty$. We use the subsequence $(2^n)_n$ to make the above argument more transparent and, as stated in the proof of Theorem \ref{Th:main for single} {Null case (1)}, this allows us to use the mixing approximation. First, we consider $\mu$ has the $\phi$-mixing property with exponential rate of decay, namely $\phi(n)\lesssim\zeta^n$ for some $\zeta\in(0,1)$. Let $g_n=D'\log n$ where $D'=\frac{1-\frac{\log4}{\log\zeta}}{\log2}>0$. By the equation obtained in \eqref{Eq:E(Q_n(x))}, we have 
\begin{align}\label{Ineq: E(tilde(Q))}
    \notag\E({Q}(\ulx))&=\sum_{n=0}^{\infty}  \E({Q}_n(\ulx))=\sum_{n=0}^{\infty}\sum_{\substack{ i\in L_n^{\gamma}\\j\in R_n^{\gamma}}} \sum_{A\in\Z^{k_{2^n}}}\mu\left(A\cap \sigma^{-(j-i)}(A)\right)\\&  =\sum_{n=0}^{\infty}\sum_{\substack{ i\in L_n^{\gamma}\\j\in R_n^{\gamma}}} \sum_{A\in\Z^{k_{2^n}}} \left(\mu(A)^2+\mathcal{E}_n(A)\right)   =\gamma^2\sum_{n=0}^{\infty}2^{2n}Y_{k_{2^n}}+\sum_{n=0}^{\infty}\gamma^2 2^{2n}\sum_{A\in\Z^{k_{2^n}}}\mathcal{E}_n(A),
\end{align}
 where in the second line $\mathcal{E}_n(A)$ denotes the error that we can bound by $\pm\mu(A)\phi(g_{2^n})$, using the mixing property. Now, by \eqref{Ineq: err of phi}, for some constant $C>0$, we have
\begin{align*}
    \sum_{n=0}^{\infty}\left|\gamma^2 2^{2n}\sum_{A\in\Z^{k_{2^n}}}\mathcal{E}_n(A)\right|\le C\gamma^2\sum_{n=0}^{\infty}\zeta^n<\infty,
\end{align*}
as $\zeta\in(0,1)$, which implies that the series of the second term in \eqref{Ineq: E(tilde(Q))} is absolutely convergent. The series in the first summand converges, as we assumed $(nY_{k_{n}})_n$ is decreasing and $\sum_{n=0}^{\infty}nY_{k_{n}}<\infty$, which by Lemma \ref{Lemma: Aux Ser}, we have
$$\sum_{n=0}^{\infty}nY_{k_{n}}<\infty\iff\sum_{n=0}^{\infty}(2^n)^2Y_{k_{2^n}}<\infty.$$

Hence, $\E({Q}(\ulx))<\infty$ for a system with a $\phi$-mixing measure.

Now, if we consider $\mu$ as a $\psi$-mixing measure with any rate of decay, with the same arguments as in \eqref{Ineq: E(tilde(Q))}, we have 
\begin{align}\label{Ineq: E(tilde(Q))(psi)}
    &\E({Q}(\ulx))=\sum_{n=0}^{\infty}\sum_{\substack{ i\in L_n^{\gamma}\\j\in R_n^{\gamma}}} \sum_{A\in\Z^{k_{2^n}}} \left(\mu(A)^2+\mathcal{E}'_n(A)\right)=\gamma^2\sum_{n=0}^{\infty}2^{2n}Y_{k_{2^n}}+\sum_{n=0}^{\infty}\gamma^2 2^{2n}\sum_{A\in\Z^{k_{2^n}}}\mathcal{E}'_n(A),
\end{align}
where the term $\mathcal{E}'_n(A)$ is obtained by the mixing property and can be bounded by $\pm\mu(A)^2\psi(g_{2^n})$. Now, using \eqref{Ineq;err of psi}, the second series in \eqref{Ineq: E(tilde(Q))(psi)} is absolutely convergent as we have
\begin{align*}
    \sum_{n=0}^{\infty}\left|\gamma^2 2^{2n}\sum_{A\in\Z^{k_{2^n}}}\mathcal{E}'_n(A)\right|\le \gamma^2\sum_{n=0}^{\infty}2^{2n}Y_{k_{2^n}}\psi(g_{2^n})\le \gamma^2M\sum_{n=0}^{\infty}2^{2n}Y_{k_{2^n}}<\infty,
\end{align*}
for some constant $M>0$, where in the second inequality we use the converging property of $\psi(\cdot)$, as it gives us the upper bound $M$. The convergence of the first series in \eqref{Ineq: E(tilde(Q))(psi)} is established using an argument the same as that in the case $\phi$-mixing.

Hence, $\E({Q}(\ulx))<\infty$ for a system with a $\psi$-mixing measure with any rate of decay of $\psi$ and the proof is complete.
\end{proof}

The next proof follows the same idea as in the proof of Theorem \ref{Theorem: Main for diff lngth} full measure case (a). To define the counting random variable, we use the approach from the proof of \cite[Theorem 1.1]{Zh} to obtain the result.

\begin{proof}[ Proof of Theorem \ref{Th:main for single} {\textbf{Full measure case (a)}}] 
Let $(k_n)_n$ be an increasing sequence \st $k_n\lesssim\log n$. In this proof, we also use the definition of the counting map $Q_n(\ulx)$ on $\Omega$ given in \eqref{Def:Q_n}. 

Since the sequence $(k_n)$ is increasing, by the same argument as at the beginning of the proof of Theorem \ref{Theorem: Main for diff lngth} Full measure case (a), to show that $\mu(\liminf_n G_n)=1$, it is enough to show that $\E\left(Q_{n}(\ulx)\right)\to\infty$ and also $\sum_{n=1}^\infty\frac{\E\left(Q_{n}^2\right)-\E\left(Q_{n}\right)^2}{\E\left(Q_{n}\right)^2}<\infty$. We first establish these results in the $\phi$-mixing setting, then we consider a $\psi$-mixing measure with the decay rate of $\psi(n)\lesssim n^{-\beta}$, for some $\beta>1$, and then we finish the proof by obtaining $\E\left(Q_{n}(\ulx)\right)\to\infty$ and also $\sum_{n=1}^\infty\frac{\E\left(Q_{n}^2\right)-\E\left(Q_{n}\right)^2}{\E\left(Q_{n}\right)^2}<\infty$ for a $\psi$-mixing measure \st $\psi(n)\lesssim n^{-\beta}$, for some $\beta\in(0,1]$.

First, assume that $\mu$ is left $\phi$-mixing \st $\phi(n)\le C\zeta^n$ for some $C>0$ and $\zeta\in(0,1)$. Let $g_n=D\log n$ where $D=\frac{1-\frac{\log16}{\log\zeta}}{\log2}>0$. 

To prove $\E\left(Q_{n}(\ulx)\right)\to\infty$, using the equality obtained in \eqref{Eq:E(Q_n(x))}, we have
\begin{equation}\label{E(Q) to infty}    \E(Q_n(\ulx))=\gamma^22^{2n}Y_{k_{2^n}}+\gamma^22^{2n}\sum_{A\in\Z^{k_{2^n}}}\mathcal{E}_n(A)\gtrsim\gamma^2\left(n\log2\right)^{4+\eps}+\gamma^22^{2n}\sum_{A\in\Z^{k_{2^n}}}\mathcal{E}_n(A)\to\infty,
\end{equation}
 where in the estimate, we use the assumption $n^2Y_{k_n}\gtrsim\left(\log n\right)^{4+\eps}$ and the second summand vanishes as we show in \eqref{Ineq: err of phi}.  

Here, we note that 
\begin{align}\label{Estmt for E^2 phi}
\notag\E(Q_n(\ulx))^2&=\gamma^42^{4n}Y_{k_{2^n}}^2+\gamma^42^{4n}\sum_{A\in\Z^{k_{2^n}}}\mathcal{E}_n(A)^2+2\gamma^42^{4n}Y_{k_{2^n}}\sum_{A\in\Z^{k_{2^n}}}\mathcal{E}_n(A)\\&\notag\ge \gamma^42^{4n}Y_{k_{2^n}}^2-\gamma^42^{4n}Y_{k_{2^n}}\zeta^{2g_{2^n}}-2\gamma^42^{4n}Y_{k_{2^n}}\zeta^{g_{2^n}} \\&\gtrsim2^{4n}Y_{k_{2^n}}^2 -2^{4n}Y_{k_{2^n}}\zeta^{2g_{2^n}}=2^{4n}Y_{k_{2^n}}(Y_{k_{2^n}}-\zeta^{2g_{2^n}}),
\end{align}
which will be useful in the subsequent calculations.

To show that $\sum_{n=1}^\infty\frac{\E\left(Q_{n}^2\right)-\E\left(Q_{n}\right)^2}{\E\left(Q_{n}\right)^2}<\infty$, we first estimate $Q_{n}^2$ as follows,
\begin{align*}
    Q_n(\ulx)^2=\sum_{A,B\in\Z^{k_{2^n}}}\sum_{\substack{ i_1,i_2\in L_n^{\gamma}\\j_1,j_2\in R_n^{\gamma}}} \mathbb{1}_{A}\left(\sigma^{i_1}\ulx\right)\mathbb{1}_{A}\left(\sigma^{j_1}\ulx\right)\mathbb{1}_{B}\left(\sigma^{i_2}\ulx\right)\mathbb{1}_{B}\left(\sigma^{j_2}\ulx\right).
\end{align*}
Without loss of generality, assume that $j_2>j_1,i_2>i_1$, then we can calculate $\E\left(Q_{n}^2(\ulx)\right)$, with the same arguments used in \eqref{Eq: E(S_n)^2}, to obtain
\begin{align}
   \notag\E\left(Q_{n}^2(\ulx)\right)&=\sum_{A,B\in\Z^{k_{2^n}}}\sum_{\substack{ i_1,i_2\in L_n^{\gamma}\\j_1,j_2\in R_n^{\gamma}}} \mu\left(\sigma^{-i_1}A\cap\sigma^{-j_1}A\cap\sigma^{-i_2}B\cap\sigma^{-j_2}B\right)\\&\notag=\sum_{A,B\in\Z^{k_{2^n}}}\sum_{\substack{ i_1,i_2\in L_n^{\gamma}\\j_1,j_2\in R_n^{\gamma}}} \mu\left(A\cap\sigma^{-(j_1-i_1)}A\cap\sigma^{-(i_2-i_1)}B\cap\sigma^{-(j_2-i_1)}B\right).
\end{align} 
Now, depending on whether the gaps $i_2-i_1,j_2-j_1$ are larger than $g_{2^n}+k_{2^n}$, so that the mixing property can be applied, or not, we rewrite $\E\left(Q_{n}^2(\ulx)\right)$ as the following four sums,
\begin{align}\label{Four summnds for E(Q_n)^2}
    \notag\E\left(Q_{n}^2(\ulx)\right)&=\sum_{A,B\in\Z^{k_{2^n}}}\sum_{\substack{ i_1,i_2\in L_n^{\gamma}\\j_1,j_2\in R_n^{\gamma}\\i_2-i_1>g_{2^n}+k_{2^n}\\j_2-j_1>g_{2^n}+k_{2^n}}} \mu\left(A\cap\sigma^{-(j_1-i_1)}A\cap\sigma^{-(i_2-i_1)}B\cap\sigma^{-(j_2-i_1)}B\right)\\&\notag+\sum_{A,B\in\Z^{k_{2^n}}}\sum_{\substack{ i_1,i_2\in L_n^{\gamma}\\j_1,j_2\in R_n^{\gamma}\\i_2-i_1\le g_{2^n}+k_{2^n}\\j_2-j_1\le g_{2^n}+k_{2^n}}} \mu\left(A\cap\sigma^{-(j_1-i_1)}A\cap\sigma^{-(i_2-i_1)}B\cap\sigma^{-(j_2-i_1)}B\right)\\&\notag+ \sum_{A,B\in\Z^{k_{2^n}}}\sum_{\substack{ i_1,i_2\in L_n^{\gamma}\\j_1,j_2\in R_n^{\gamma}\\i_2-i_1\le g_{2^n}+k_{2^n}\\j_2-j_1> g_{2^n}+k_{2^n}}} \mu\left(A\cap\sigma^{-(j_1-i_1)}A\cap\sigma^{-(i_2-i_1)}B\cap\sigma^{-(j_2-i_1)}B\right)\\&+\sum_{A,B\in\Z^{k_{2^n}}}\sum_{\substack{ i_1,i_2\in L_n^{\gamma}\\j_1,j_2\in R_n^{\gamma}\\i_2-i_1> g_{2^n}+k_{2^n}\\j_2-j_1\le g_{2^n}+k_{2^n}}} \mu\left(A\cap\sigma^{-(j_1-i_1)}A\cap\sigma^{-(i_2-i_1)}B\cap\sigma^{-(j_2-i_1)}B\right).
\end{align}
We now denote the four summands above by \textbf{(i)}, \textbf{(ii)}, \textbf{(iii)} and \textbf{(iv)} and derive an upper bound for each.

To obtain an upper bound for \textbf{(i)}, since $j_2-i_1>j_1-i_1>i_2-i_1$, we naturally begin by considering the largest gap.

First, let $H:=A\cap\sigma^{-(j_1-i_1)}A\cap\sigma^{-(i_2-i_1)}B$, to apply the mixing property for $\mu\left(H\cap\sigma^{-(j_2-i_1)}B\right)$, as $H\in\A^{k_{2^n}+j_1-i_1}$, the gap $j_2-i_1$ should be greater than $g_{2^n}+k_{2^n}+j_1-i_1$ and since in \textbf{(i)}, we have $j_2-j_1>g_{2^n}+k_{2^n}$, the required condition is satisfied and we can use $\phi$-mixing property, therefore we have
\begin{align}\label{(i)}
    \notag\textbf{(i)}&=\sum_{A,B\in\Z^{k_{2^n}}}\sum_{\substack{ i_1,i_2\in L_n^{\gamma}\\j_1,j_2\in R_n^{\gamma}\\i_2-i_1>g_{2^n}+k_{2^n}\\j_2-j_1>g_{2^n}+k_{2^n}}}\mu\left(H\cap\sigma^{-(j_2-i_1)}B\right)\\&\notag\le \sum_{A,B\in\Z^{k_{2^n}}}\sum_{\substack{ i_1,i_2\in L_n^{\gamma}\\j_1,j_2\in R_n^{\gamma}\\i_2-i_1>g_{2^n}+k_{2^n}\\j_2-j_1>g_{2^n}+k_{2^n}}}\mu\left(H\right)\mu(B)+\mu(H)\phi(g_{2^n})\\&\notag= \sum_{A,B\in\Z^{k_{2^n}}}\sum_{\substack{ i_1,i_2\in L_n^{\gamma}\\j_1,j_2\in R_n^{\gamma}\\i_2-i_1>g_{2^n}+k_{2^n}\\j_2-j_1>g_{2^n}+k_{2^n}}} \left(\left(\mu\left(A\cap\sigma^{-(i_2-i_1)}B\right)\mu(A)+\mathcal{E}_n\left(A\cap\sigma^{-(i_2-i_1)}B\right)\right)\mu(B)\right.\\&\notag\qquad\qquad\qquad\qquad\qquad\qquad\qquad\qquad\qquad\qquad\qquad\qquad\qquad\qquad\qquad\qquad\quad\left.+\mu(H)\phi(g_{2^n})\right)\\&\notag\le \sum_{A,B\in\Z^{k_{2^n}}}\sum_{\substack{ i_1,i_2\in L_n^{\gamma}\\j_1,j_2\in R_n^{\gamma}\\i_2-i_1>g_{2^n}+k_{2^n}\\j_2-j_1>g_{2^n}+k_{2^n}}}\left(\left(\left(\mu(A)\mu(B)+\mu(A)\phi(g_{2^n})\right)\mu(A)+\mathcal{E}_n\left(A\cap\sigma^{-(i_2-i_1)}B\right)\right)\mu(B)\right.\\&\notag\qquad\qquad\qquad\qquad\qquad\qquad\qquad\qquad\qquad\qquad\qquad\qquad\qquad\qquad\qquad\qquad\quad\left.+\mu(H)\phi(g_{2^n})\right)\\&\notag=\sum_{A,B\in\Z^{k_{2^n}}}\sum_{\substack{ i_1,i_2\in L_n^{\gamma}\\j_1,j_2\in R_n^{\gamma}\\i_2-i_1>g_{2^n}+k_{2^n}\\j_2-j_1>g_{2^n}+k_{2^n}}}\left(\mu(A)^2\mu(B)^2+\mu(A)^2\mu(B)\phi(g_{2^n})+\mathcal{E}_n\left(A\cap\sigma^{-(i_2-i_1)}B\right)\mu(B)\right.\\&\notag\qquad\qquad\qquad\qquad\qquad\qquad\qquad\qquad\qquad\qquad\qquad\qquad\qquad\qquad\qquad\qquad\quad\left.+\mu(H)\phi(g_{2^n})\right)\\&\notag=\sum_{\substack{ i_1,i_2\in L_n^{\gamma}\\j_1,j_2\in R_n^{\gamma}\\i_2-i_1>g_{2^n}+k_{2^n}\\j_2-j_1>g_{2^n}+k_{2^n}}}\left(\sum_{A,B\in\Z^{k_{2^n}}}\left(\mu(A)^2\mu(B)^2+\mu(A)^2\mu(B)\phi(g_{2^n})+\mathcal{E}_n\left(A\cap\sigma^{-(i_2-i_1)}B\right)\mu(B)\right.\right.\\&\notag\qquad\qquad\qquad\qquad\qquad\qquad\qquad\qquad\qquad\qquad\qquad\qquad\qquad\qquad\qquad\qquad\quad\left.\left.+\mu(H)\phi(g_{2^n})\right)\right)\\&\notag\le\sum_{\substack{ i_1,i_2\in L_n^{\gamma}\\j_1,j_2\in R_n^{\gamma}\\i_2-i_1>g_{2^n}+k_{2^n}\\j_2-j_1>g_{2^n}+k_{2^n}}}\left(Y_{k_{2^n}}^2+Y_{k_{2^n}}\phi(g_{2^n})+Y_{k_{2^n}}\phi(g_{2^n})+\phi(g_{2^n})\right)\\&=\gamma^4(2^n)^4Y_{k_{2^n}}^2+2\gamma^4(2^n)^4Y_{k_{2^n}}\phi(g_{2^n})+\gamma^4(2^n)^4\phi(g_{2^n}),
\end{align}
where in the second equality the expression $\mu(H)=\mu\left(A\cap\sigma^{-(i_2-i_1)}B\cap\sigma^{-(j_1-i_1)}A\right)$ is approximated, following the arguments in \eqref{Eq:E(Q_n(x))} and \eqref{Reason for using 2^n}, by the following expression $$\mu(A\cap\sigma^{-(i_2-i_1)}B)\mu(A)+\mathcal{E}_n(A\cap\sigma^{-(i_2-i_1)}B),$$ where $\mathcal{E}_n(A\cap\sigma^{-(i_2-i_1)}B)$ denotes the error that we can bound by $\pm\mu(A\cap\sigma^{-(i_2-i_1)}B)\phi(g_{2^n})$, using the mixing property. This upper bound is then used in the third inequality. In the second inequality, we use the $\phi$-mixing property, due to the condition $i_2-i_1>g_{2^n}+k_{2^n}$. It should also be noted that, to obtain the third inequality, we use the facts that $\sum_{A\in\Z^{k_{2^n}}}\mu(A)=1$ and $\sum_{A\in\Z^{k_{2^n}}}\mu(A\cap\sigma^{-(i_2-i_1)}B\cap\sigma^{-(j_1-i_1)}A)=\mu(B)$. Note that, similarly, a lower bound for \textbf{(i)} can be obtained as follows,
$$\textbf{(i)}\ge\gamma^4(2^n)^4Y_{k_{2^n}}^2-2\gamma^4(2^n)^4Y_{k_{2^n}}\phi(g_{2^n})-\gamma^4(2^n)^4\phi(g_{2^n}),$$
and using \eqref{E(Q) to infty}, we have $$\E(Q_n)^2= \gamma^42^{4n}Y_{k_{2^n}}^2+\gamma^42^{4n}\sum_{A\in\Z^{k_{2^n}}}\mathcal{E}_n(A)^2+2\gamma^42^{4n}Y_{k_{2^n}}\sum_{A\in\Z^{k_{2^n}}}\mathcal{E}_n(A),$$  which consequently yields 
\begin{align}\label{i-E(Q_n)}
    \notag\left|\textbf{(i)}-\E(Q_n)^2  \right|&\le2\gamma^4(2^n)^4Y_{k_{2^n}}\left(\phi(g_{2^n})-\sum_{A\in\Z^{k_{2^n}}}\mathcal{E}_n(A)\right)+\gamma^4(2^n)^4\left(\phi(g_{2^n})-\sum_{A\in\Z^{k_{2^n}}}\mathcal{E}_n(A)^2\right)\\&\notag\le 4\gamma^4(2^n)^4Y_{k_{2^n}}\phi(g_{2^n})+\gamma^4(2^n)^4\left(\phi(g_{2^n})+Y_{k_{2^n}}\phi(g_{2^n})\right)\\&\notag =5\gamma^4(2^n)^4Y_{k_{2^n}}\phi(g_{2^n})+\gamma^4(2^n)^4\phi(g_{2^n})\\&\lesssim\left(n\log2\right)^{4+\eps}2^{2n}\zeta^{g_{2^n}}+2^{4n}\zeta^{g_{2^n}}\lesssim\left(n\log2\right)^{4+\eps}\left(\frac{\zeta}{4}\right)^n+\zeta^n ,
\end{align}
where in the second inequality we use the lower bound of $\mathcal{E}_n(A)$, that is $-\mu(A)\phi(g_{2^n})$, in the first estimate we use the exponential rate of decay of $\phi(\cdot)$ and the assumption $n^2Y_{k_n}\gtrsim(\log n)^{4+\eps}$. To see how the last estimate is obtained, consider calculations in \eqref{Ineq:idea of calcul eta}, which actually show that $2^{2n}\zeta^{g_{2^n}}\lesssim\left(\frac{\zeta}{4}\right)^n$ and $2^{4n}\zeta^{g_{2^n}}\lesssim\zeta^n$. 

In order to show that $\sum_{n=0}^{\infty}\frac{\left|\textbf{(i)}-\E(Q_n)^2  \right|}{\E(Q_n)^2}<\infty$, first observe that, the second summand in \eqref{i-E(Q_n)} over $\E(Q_n)^2$ is summable as we have
\begin{align*}
    \frac{\zeta^n}{\E(Q_n)^2}\lesssim\frac{\zeta^n}{2^{4n}Y_{k_{2^n}}(Y_{k_{2^n}}-\zeta^{2g_{2^n}})}\lesssim\frac{\zeta^n}{\left(n\log2\right)^{8+2\eps}-\left(n\log2\right)^{4+\eps}\left(\frac{\zeta^2}{4}\right)^n},
\end{align*}
where in the first estimate we use \eqref{Estmt for E^2 phi} and the second estimate is obtained by the condition $n^2Y_{k_n}\gtrsim(\log n)^{4+\eps}$.
For the first summand in \eqref{i-E(Q_n)}, we have
\begin{align*}
   \frac{\left(n\log2\right)^{4+\eps}\left(\frac{\zeta}{4}\right)^n}{\E(Q_n)^2}&\lesssim \frac{\left(n\log2\right)^{4+\eps}\left(\frac{\zeta}{4}\right)^n}{2^{4n}Y_{k_{2^n}}(Y_{k_{2^n}}-\zeta^{2g_{2^n}})}\lesssim\frac{\left(\frac{\zeta}{4}\right)^n}{\left(n\log2\right)^{4+\eps}-\left(\frac{\zeta^2}{4}\right)^n},
\end{align*}
which is summable as $\zeta\in(0,1)$, where in the first estimate we use \eqref{Estmt for E^2 phi} and in the second estimate we employed the assumption $n^2Y_{k_n}\gtrsim(\log n)^{4+\eps}$. 

Hence, the series $\sum_{n=0}^{\infty}\frac{\textbf{(i)}-\E(Q_n)^2 }{\E(Q_n)^2}$ is absolutely convergent. 
It remains only to establish the convergence of the series $\sum_{n=0}^{\infty}\frac{\textbf{(ii)}+\textbf{(iii)}+\textbf{(iv)}}{\E(Q_n)^2}$. To obtain an upper bound for \textbf{(ii)}, we have
\begin{align}\label{(ii)}
    \notag\textbf{(ii)}&\le \sum_{A,B\in\Z^{k_{2^n}}}\sum_{\substack{ i_1,i_2\in L_n^{\gamma}\\j_1,j_2\in R_n^{\gamma}\\i_2-i_1\le g_{2^n}+k_{2^n}\\j_2-j_1\le g_{2^n}+k_{2^n}}} \mu\left(A\cap\sigma^{-(i_2-i_1)}B\cap\sigma^{-(j_1-i_1)}A\right)\\&\notag= \sum_{A,B\in\Z^{k_{2^n}}}\sum_{\substack{ i_1,i_2\in L_n^{\gamma}\\j_1,j_2\in R_n^{\gamma}\\i_2-i_1\le g_{2^n}+k_{2^n}\\j_2-j_1\le g_{2^n}+k_{2^n}}} \mu\left(A\cap\sigma^{-(i_2-i_1)}B\right)\mu(A)+\mathcal{E}_n(A\cap\sigma^{-(i_2-i_1)}B))\\&\notag\le\sum_{\substack{ i_1,i_2\in L_n^{\gamma}\\j_1,j_2\in R_n^{\gamma}\\i_2-i_1\le g_{2^n}+k_{2^n}\\j_2-j_1\le g_{2^n}+k_{2^n}}}\sum_{A\in\Z^{k_{2^n}}}\left(\sum_{B\in\Z^{k_{2^n}}}\left(\mu\left(A\cap\sigma^{-(i_2-i_1)}B\right)\mu(A)+\mu\left(A\cap\sigma^{-(i_2-i_1)}B\right)\phi(g_{2^n})\right)\right)\\&=\sum_{\substack{ i_1,i_2\in L_n^{\gamma}\\j_1,j_2\in R_n^{\gamma}\\i_2-i_1\le g_{2^n}+k_{2^n}\\j_2-j_1\le g_{2^n}+k_{2^n}}}\sum_{A\in\Z^{k_{2^n}}}\left(\mu(A)^2+\mu(A)\phi(g_{2^n})\right)=\gamma^2(2^n)^2\left(g_{2^n}+k_{2^n}\right)^2\left(Y_{k_{2^n}}+\phi(g_{2^n})\right),
\end{align}
where in the first equality the expression $\mu\left(A\cap\sigma^{-(i_2-i_1)}B\cap\sigma^{-(j_1-i_1)}A\right)$ is approximated, following the arguments in \eqref{Eq:E(Q_n(x))} and \eqref{Reason for using 2^n}, where $\mathcal{E}_n(A\cap\sigma^{-(i_2-i_1)}B))$ denotes the error that we can bound by $\pm\mu(A\cap\sigma^{-(i_2-i_1)}B)\phi(g_{2^n})$ using mixing property.

Before deriving an upper bound for \textbf{(iii)}, it should be noted that, since \textbf{(iii)} and \textbf{(iv)} are symmetric, the upper bound obtained for \textbf{(iii)} also holds for  \textbf{(iv)}. Therefore, it suffices to derive an upper bound only for \textbf{(iii)}, which we obtain as follows.
\begin{align}\label{(iii)}
   \notag \textbf{(iii)}&\le \sum_{A,B\in\Z^{k_{2^n}}}\sum_{\substack{ i_1,i_2\in L_n^{\gamma}\\j_1,j_2\in R_n^{\gamma}\\i_2-i_1\le g_{2^n}+k_{2^n}\\j_2-j_1>g_{2^n}+k_{2^n}}} \left(\left(\mu\left(A\cap\sigma^{-(i_2-i_1)}B\right)\mu(A)+\mathcal{E}_n(A\cap\sigma^{-(i_2-i_1)}B))\right)\mu(B)\right.\\&\notag\qquad\qquad\qquad\qquad\qquad\qquad\qquad\qquad\qquad\qquad\qquad\qquad\qquad\qquad\qquad\qquad\quad\left.+\mu(H)\phi(g_{2^n})\right)\\&\notag=\sum_{\substack{ i_1,i_2\in L_n^{\gamma}\\j_1,j_2\in R_n^{\gamma}\\i_2-i_1\le g_{2^n}+k_{2^n}\\j_2-j_1>g_{2^n}+k_{2^n}}}\left(\sum_{A,B\in\Z^{k_{2^n}}}\int\mathbb{1}_{A\cap\sigma^{-(i_2-i_1)}B}(\ulx)\mu(A)\mu(B)d\mu(\ulx)\right.\\&\notag\qquad\qquad\qquad\qquad\quad\quad\quad\left.+\sum_{A,B\in\Z^{k_{2^n}}}\mathcal{E}_n(A\cap\sigma^{-(i_2-i_1)}B))\mu(B)+\sum_{A,B\in\Z^{k_{2^n}}}\mu(H)\phi(g_{2^n})\right)\\&\notag\le \sum_{\substack{ i_1,i_2\in L_n^{\gamma}\\j_1,j_2\in R_n^{\gamma}\\i_2-i_1\le g_{2^n}+k_{2^n}\\j_2-j_1>g_{2^n}+k_{2^n}}}\left(\int\sum_{A\in\Z^{k_{2^n}}}\mathbb{1}_A(\ulx)\mu(A)\sum_{B\in\Z^{k_{2^n}}}\mathbb{1}_{\sigma^{-(i_2-i_1)}B}(\ulx)\mu(B)d\mu(\ulx)\right.\\&\notag \qquad\qquad\qquad\qquad\qquad\qquad\qquad\qquad\qquad\qquad\qquad\qquad\qquad\qquad\quad+\left.Y_{k_{2^n}}\phi(g_{2^n})+\phi(g_{2^n})\right)\\&\notag\le \sum_{\substack{ i_1,i_2\in L_n^{\gamma}\\j_1,j_2\in R_n^{\gamma}\\i_2-i_1\le g_{2^n}+k_{2^n}\\j_2-j_1>g_{2^n}+k_{2^n}}}\left(\left(\int\left(\sum_{A\in\Z^{k_{2^n}}}\mathbb{1}_A(\ulx)\mu(A)\right)^2d\mu(\ulx)\right)^{1/2}\right.\\&\notag \qquad\qquad\qquad\qquad\cdot\left.\left(\int\left(\sum_{B\in\Z^{k_{2^n}}}\mathbb{1}_{\sigma^{-(i_2-i_1)}B}(\ulx)\mu(B)\right)^2d\mu(\ulx)\right)^{1/2}+Y_{k_{2^n}}\phi(g_{2^n})+\phi(g_{2^n})\right)\\&\notag= \sum_{\substack{ i_1,i_2\in L_n^{\gamma}\\j_1,j_2\in R_n^{\gamma}\\i_2-i_1\le g_{2^n}+k_{2^n}\\j_2-j_1>g_{2^n}+k_{2^n}}}\left(\left(\sum_{A\in\Z^{k_{2^n}}}\mu(A)^2\int\mathbb{1}_A(\ulx)d\mu(\ulx)\right)^{1/2}\right.\\&\notag \qquad\qquad\qquad\qquad\cdot\left.\left(\sum_{B\in\Z^{k_{2^n}}}\mu(B)^2\int\mathbb{1}_{\sigma^{-(i_2-i_1)}B}(\ulx)d\mu(\ulx)\right)^{1/2}+Y_{k_{2^n}}\phi(g_{2^n})+\phi(g_{2^n})\right)\\&\notag= \sum_{\substack{ i_1,i_2\in L_n^{\gamma}\\j_1,j_2\in R_n^{\gamma}\\i_2-i_1\le g_{2^n}+k_{2^n}\\j_2-j_1>g_{2^n}+k_{2^n}}}\left(\sum_{A\in\Z^{k_{2^n}}}\mu(A)^3+Y_{k_{2^n}}\phi(g_{2^n})+\phi(g_{2^n})\right)\\&\notag \le \sum_{\substack{ i_1,i_2\in L_n^{\gamma}\\j_1,j_2\in R_n^{\gamma}\\i_2-i_1\le g_{2^n}+k_{2^n}\\j_2-j_1>g_{2^n}+k_{2^n}}}\left(\left(\sum_{A\in\Z^{k_{2^n}}}\mu(A)^2\right)^{3/2}+Y_{k_{2^n}}\phi(g_{2^n})+\phi(g_{2^n})\right)\\&=\gamma^3(2^n)^3(g_{2^n}+k_{2^n})\left(\left(Y_{k_{2^n}}\right)^{3/2}+Y_{k_{2^n}}\phi(g_{2^n})+\phi(g_{2^n})\right),
\end{align}
where the first inequality follows from the arguments used for the first inequality and second equality of \eqref{(i)} and the remaining arguments follow the same reasoning as that employed in \eqref{Ineq:III}. 

Consequently, by summing the upper bounds obtained in \eqref{(ii)} and \eqref{(iii)} the following upper bound is obtained for $\frac{\textbf{(ii)}+\textbf{(iii)}+\textbf{(iv)}}{\E(Q_n)^2}$, 
\begin{align}\label{upr bnd Sigma E(Q^2)-E(Q)^2/E(Q)^2}
   & \frac{\gamma^2(2^n)^2\left(g_{2^n}+k_{2^n}\right)^2\left(Y_{k_{2^n}}+\phi(g_{2^n})\right)}{\E(Q_n(\ulx))^2}+\frac{2\gamma^3(2^n)^3(g_{2^n}+k_{2^n})\left(\left(Y_{k_{2^n}}\right)^{3/2}+Y_{k_{2^n}}\phi(g_{2^n})+\phi(g_{2^n})\right)}{\E(Q_n(\ulx))^2},
\end{align}

It is enough to show that each summand in \eqref{upr bnd Sigma E(Q^2)-E(Q)^2/E(Q)^2} is summable. We begin with the first term,
\begin{align}\label{summability of summand 1}
\notag&\frac{\gamma^2(2^n)^2\left(g_{2^n}+k_{2^n}\right)^2\left(Y_{k_{2^n}}+\phi(g_{2^n})\right)}{\E(Q_n(\ulx))^2}\lesssim\frac{(2^n)^2\left(g_{2^n}+k_{2^n}\right)^2\left(Y_{k_{2^n}}+\phi(g_{2^n})\right)}{2^{4n}Y_{k_{2^n}}(Y_{k_{2^n}}-\zeta^{2g_{2^n}})}\\&\notag\qquad\qquad\qquad\qquad\quad=\frac{\left(g_{2^n}+k_{2^n}\right)^2}{2^{2n}(Y_{k_{2^n}}-\zeta^{2g_{2^n}})}+\frac{\left(g_{2^n}+k_{2^n}\right)^2\phi(g_{2^n})}{2^{2n}Y_{k_{2^n}}(Y_{k_{2^n}}-\zeta^{2g_{2^n}})}\\&\notag\qquad\qquad\qquad\quad\qquad\lesssim \frac{\left(n\log2\right)^2}{(n\log2)^{4+\eps}-\left(\frac{\zeta^2}{4}\right)^n}+\frac{\left(n\log2\right)^2\zeta^{g_{2^n}}}{(n\log2)^{4+\eps}(Y_{k_{2^n}}-\zeta^{2g_{2^n}})}\\&\notag\qquad\qquad\qquad\qquad\quad= \frac{1}{(n\log2)^{2+\eps}-\frac{\left(\frac{\zeta^2}{4}\right)^n}{\left(n\log2\right)^2}}+\frac{\zeta^{g_{2^n}}}{(n\log2)^{2+\eps}Y_{k_{2^n}}-(n\log2)^{2+\eps}\zeta^{2g_{2^n}}}\\&\notag\qquad\qquad\qquad\qquad\quad=\frac{1}{(n\log2)^{2+\eps}-\frac{\left(\frac{\zeta^2}{4}\right)^n}{\left(n\log2\right)^2}}+\frac{(2^n)^2\zeta^{g_{2^n}}}{(n\log2)^{2+\eps}(2^n)^2Y_{k_{2^n}}-(n\log2)^{2+\eps}(2^n)^2\zeta^{2g_{2^n}}}\\&\qquad\qquad\qquad\qquad\quad\lesssim \frac{1}{(n\log2)^{2+\eps}-\frac{\left(\frac{\zeta^2}{4}\right)^n}{\left(n\log2\right)^2}}+\frac{\left(\zeta/4\right)^n}{(n\log2)^{6+2\eps}-(n\log2)^{2+\eps}\left(\frac{\zeta^2}{4}\right)^n},
\end{align}
which is summable, where the first estimate is obtained by \eqref{Estmt for E^2 phi}, the second estimate is due to the definition of $k_n$ and $g_n$ in the top and the condition $n^2Y_{k_n}\gtrsim(\log n)^{4+\eps}$ in the denominator, and also the last estimate is obtained by the condition $n^2Y_{k_n}\gtrsim(\log n)^{4+\eps}$ which is used in the second summand. It should be noted that we use the inequality $2^{2n}\zeta^{g_{2^n}}\le(\zeta/4)^n$, in view of the calculations carried out in \eqref{Ineq:idea of calcul eta}.

To show that the second summand in \eqref{upr bnd Sigma E(Q^2)-E(Q)^2/E(Q)^2} is summable, we have
\begin{align}\label{summability of summand 2}
\notag&\frac{2\gamma^3(2^n)^3(g_{2^n}+k_{2^n})\left(\left(Y_{k_{2^n}}\right)^{3/2}+Y_{k_{2^n}}\phi(g_{2^n})+\phi(g_{2^n})\right)}{\E(Q_n(\ulx))^2}\\&\notag\qquad \lesssim \frac{(2^n)^3(g_{2^n}+k_{2^n})\left(\left(Y_{k_{2^n}}\right)^{3/2}+Y_{k_{2^n}}\phi(g_{2^n})+\phi(g_{2^n})\right)}{2^{4n}Y_{k_{2^n}}(Y_{k_{2^n}}-\zeta^{2g_{2^n}})}  \\& \notag\qquad\lesssim\frac{ (n\log2)2^n\left(Y_{k_{2^n}}\right)^{1/2}}{2^{2n}(Y_{k_{2^n}}-\zeta^{2g_{2^n}})}+\frac{(n\log2)2^n\zeta^{g_{2^n}}}{2^{2n}(Y_{k_{2^n}}-\zeta^{2g_{2^n}})}+\frac{(n\log2)2^n\zeta^{g_{2^n}}}{2^{2n}Y_{k_{2^n}}(Y_{k_{2^n}}-\zeta^{2g_{2^n}})}\\&\notag\qquad \lesssim \frac{n\log2}{\left(n\log2\right)^{2+\frac{\eps}{2}}-\frac{\left(\frac{\zeta^2}{2}\right)^n}{\left(n\log2\right)^{2+\frac{\eps}{2}}}}+\frac{n\log2\left(\frac{\zeta^2}{8}\right)^n}{\left(n\log2\right)^{4+\eps}-\left(\frac{\zeta^2}{4}\right)^n}+\frac{n\log2\left(\frac{\zeta^2}{8}\right)^n}{\left(n\log2\right)^{4+\eps}(Y_{k_{2^n}}-\zeta^{2g_{2^n}})}\\&\qquad\lesssim \frac{1}{\left(n\log2\right)^{1+\frac{\eps}{2}}-\frac{\left(\frac{\zeta^2}{2}\right)^n}{\left(n\log2\right)^{3+\frac{\eps}{2}}}}+\frac{\left(\frac{\zeta}{8}\right)^n}{\left(n\log2\right)^{3+\eps}-\frac{\left(\frac{\zeta^2}{4}\right)^n}{n\log2}}+\frac{\left(\frac{\zeta}{2}\right)^n}{\left(n\log2\right)^{7+2\eps}-(n\log2)^{3+\eps}\left(\frac{\zeta^2}{4}\right)^n},
\end{align}
which is summable, where in the first estimate we take advantage of \eqref{Estmt for E^2 phi}, in the second estimate we use the definition of $k_n$ and $g_n$ and the rate of decay of $\phi(\cdot)$ in the numerator, the third and fourth estimates are obtained by using the assumption $n^2Y_{k_{n}}\gtrsim (\log n)^{4+\eps}$ in the denominator, as we have ${n}(Y_{k_{n}})^{1/2}=\left({n^2}Y_{k_{n}}\right)^{1/2}$. Note that we use several times of the inequalities $2^{n}\zeta^{g_{2^n}}\le(\zeta/8)^n$, $2^{2n}\zeta^{g_{2^n}}\le(\zeta/4)^n$ and $2^{3n}\zeta^{g_{2^n}}\le(\zeta/2)^n$ in view of the calculations carried out in \eqref{Ineq:idea of calcul eta}.

Here, we emphasise that the exponent $4+\eps$ in condition $n^2Y_{k_{n}}\gtrsim (\log n)^{4+\eps}$ is essential for the summability of the first summand in \eqref{summability of summand 2}.

Note that, for right $\phi$-mixing, the expressions \eqref{E(Q) to infty}, \eqref{(ii)} and \eqref{(iii)}, in which we have used the mixing property, can be used exactly as stated. However, a slight modification is required for \eqref{(i)}, which does not affect the desired result and leads to the same conclusion with the same conditions. 

Therefore, for any $\phi$-mixing countable Markov shift with an exponential decay rate, we can conclude that $\mu\left(\liminf_n G_{n} \right)=1$.

Now suppose that our system is equipped with a $\psi$-mixing measure \st $\psi(n)\lesssim n^{-\beta}$ for some constant $\beta>1$. 

To show that $\E\left(Q_{n}(\ulx)\right)\to\infty$, using \eqref{E(Q_n) for psi} and the assumption $n^2Y_{k_{n}}\gtrsim (\log n)^{4+\eps}$, we have
\begin{align}\label{E to infty psi >1 singl}
\notag \E(Q_n(\ulx))&=\gamma^22^{2n}Y_{k_{2^n}}+\gamma^22^{2n}\sum_{A\in\Z^{k_{2^n}}}\mathcal{E}_n'(A)\ge\gamma^22^{2n}Y_{k_{2^n}}-\gamma^22^{2n}Y_{k_{2^n}}\psi(g_{2^n})\\&\gtrsim\gamma^2(n\log 2)^{4+\eps}(1-\psi(g_{2^n}))\to\infty,
\end{align}
since $\psi(g_{2^n})\to0$ as $n\to \infty$. 
A useful consequence of the above calculations, which will be used later, is the following:
\begin{align}\label{estmt E^2 for psi}
    \E(Q_n(\ulx))^2\gtrsim2^{4n}Y_{k_{2^n}}^2(1-\psi(g_{2^n}))^2.
\end{align}

In order to show the summability of $\frac{\E\left(Q_{n}^2\right)-\E\left(Q_{n}\right)^2}{\E\left(Q_{n}\right)^2}$, we should note that, based on the measure, we have to derive upper bounds for the four summands in \eqref{Four summnds for E(Q_n)^2}.

First, recall that $H=A\cap\sigma^{-(j_1-i_1)}A\cap\sigma^{-(i_2-i_1)}B$, then for $\textbf{(i)}$, we have,
\begin{align}\label{(i, psi)}
    \notag\textbf{(i)}&\le \left(1+\psi(g_{2^n})\right)\sum_{A,B\in\Z^{k_{2^n}}}\sum_{\substack{ i_1,i_2\in L_n^{\gamma}\\j_1,j_2\in R_n^{\gamma}\\i_2-i_1>g_{2^n}+k_{2^n}\\j_2-j_1>g_{2^n}+k_{2^n}}}\mu\left(H\right)\mu(B)\\&\notag=\left(1+\psi(g_{2^n})\right) \sum_{A,B\in\Z^{k_{2^n}}}\sum_{\substack{ i_1,i_2\in L_n^{\gamma}\\j_1,j_2\in R_n^{\gamma}\\i_2-i_1>g_{2^n}+k_{2^n}\\j_2-j_1>g_{2^n}+k_{2^n}}} \mu(B)\left(\mu\left(A\cap\sigma^{-(i_2-i_1)}B\right)\mu(A)\right.\\&\notag\qquad\qquad\qquad\qquad\qquad\qquad\qquad\qquad\qquad\qquad\qquad\qquad\qquad\left.+\mathcal{E}'_n(A\cap\sigma^{-(i_2-i_1)}B,A))\right)\\&\notag\le \left(1+\psi(g_{2^n})\right)\sum_{\substack{ i_1,i_2\in L_n^{\gamma}\\j_1,j_2\in R_n^{\gamma}\\i_2-i_1>g_{2^n}+k_{2^n}\\j_2-j_1>g_{2^n}+k_{2^n}}}\sum_{A,B\in\Z^{k_{2^n}}}\mu(B)\left(\left(\mu(A)\mu(B)\left(1+\psi(g_{2^n})\right)\right)\mu(A)\right.\\&\notag\qquad\qquad\qquad\qquad\qquad\qquad\qquad\qquad\qquad\qquad\qquad\left.+\left(\mu(A)\mu(B)\left(1+\psi(g_{2^n})\right)\right)\mu(A)\psi(g_{2^n})\right)\\&\notag\le\left(1+\psi(g_{2^n})\right)\sum_{\substack{ i_1,i_2\in L_n^{\gamma}\\j_1,j_2\in R_n^{\gamma}\\i_2-i_1>g_{2^n}+k_{2^n}\\j_2-j_1>g_{2^n}+k_{2^n}}}\left(Y_{k_{2^n}}^2\left(1+\psi(g_{2^n})\right)+Y_{k_{2^n}}^2\left(1+\psi(g_{2^n})\right)\psi(g_{2^n})\right)\\&=\left(1+\psi(g_{2^n})\right)^3\gamma^4(2^n)^4Y_{k_{2^n}}^2,
\end{align}
where an argument analogous to that in \eqref{(i)} is employed, with the difference that the upper bound of $\psi$-mixing is used in the first and second inequalities. Moreover, $\mathcal{E}'_n(A\cap\sigma^{-(i_2-i_1)}B,A))$ denotes an error term which can be bounded by $\pm\mu(A\cap\sigma^{-(i_2-i_1)}B)\mu(A)\psi(g_{2^n})$, and we used this upper bound in the third inequality to use the $\psi$-mixing for this term. On the other hand, using the lower bounds provided by the mixing property, we obtain 
$$\textbf{(i)}\ge \left(1-\psi(g_{2^n})\right)^3\gamma^4(2^n)^4Y_{k_{2^n}}^2,$$
and since by \eqref{E(Q_n) for psi}, we have 
$$\E(Q_n)^2= \gamma^42^{4n}Y_{k_{2^n}}^2+\gamma^42^{4n}\sum_{A\in\Z^{k_{2^n}}}\mathcal{E}_n'(A)^2+2\gamma^42^{4n}Y_{k_{2^n}}\sum_{A\in\Z^{k_{2^n}}}\mathcal{E}_n'(A),$$ 
therefore, we can conclude that 
\begin{align}\label{Ineq:psi singl abs cont}
    \notag &\frac{\textbf{(i)}-\E(Q_n)^2}{\E(Q_n)^2}\\&\notag\qquad \qquad \le\frac{\left(\left(1+\psi(g_{2^n})\right)^3-1\right)2^{4n}Y_{k_{2^n}}^2}{2^{4n}Y_{k_{2^n}}^2\left(1-\psi(g_{2^n})\right)^2}-\frac{2^{4n}\sum_{A\in\Z^{k_{2^n}}}\mathcal{E}_n'(A)^2}{2^{4n}Y_{k_{2^n}}^2\left(1-\psi(g_{2^n})\right)^2}-\frac{2^{4n}2Y_{k_{2^n}}\sum_{A\in\Z^{k_{2^n}}}\mathcal{E}_n'(A)}{2^{4n}Y_{k_{2^n}}^2\left(1-\psi(g_{2^n})\right)^2}\\&\notag\qquad \qquad  \le \frac{\left(1+\psi(g_{2^n})\right)^3-1}{\left(1-\psi(g_{2^n})\right)^2}-\frac{\psi(g_{2^n})^2}{\left(1-\psi(g_{2^n})\right)^2}+\frac{2\psi(g_{2^n})}{\left(1-\psi(g_{2^n})\right)^2}\\&\qquad \qquad  =\frac{5\psi(g_{2^n})+2\psi(g_{2^n})^2+\psi(g_{2^n})^3}{\left(1-\psi(g_{2^n})\right)^2},
\end{align}
which is summable as we assumed $\psi(n)\lesssim n^{-\beta}$ for some $ \beta>1$, where in the second inequality we use the lower bound of $\mathcal{E}_n'(A)$, that is $-\mu(A)^2\psi(g_{2^n})$. Similarly, by the same argument, we obtain
$$\frac{\textbf{(i)}-\E(Q_n)^2}{\E(Q_n)^2}\gtrsim \frac{-5\psi(g_{2^n})-2\psi(g_{2^n})^2-\psi(g_{2^n})^3}{\left(1-\psi(g_{2^n})\right)^2}, $$
which in fact shows that the series $\sum_{n=0}^{\infty}\frac{\textbf{(i)}-\E(Q_n)^2 }{\E(Q_n)^2}$ is absolutely convergent.

Now we only need to show that $\sum_{n=0}^{\infty}\frac{\textbf{(ii)}+\textbf{(iii)}+\textbf{(iv)}}{\E(Q_n)^2}<\infty$. To obtain an upper bound for \textbf{(ii)}, we have
\begin{align}\label{(ii, psi)}
    \notag\textbf{(ii)}&\le \sum_{A,B\in\Z^{k_{2^n}}}\sum_{\substack{ i_1,i_2\in L_n^{\gamma}\\j_1,j_2\in R_n^{\gamma}\\i_2-i_1\le g_{2^n}+k_{2^n}\\j_2-j_1\le g_{2^n}+k_{2^n}}} \mu\left(A\cap\sigma^{-(i_2-i_1)}B\cap\sigma^{-(j_1-i_1)}A\right)\\&\notag=\sum_{\substack{ i_1,i_2\in L_n^{\gamma}\\j_1,j_2\in R_n^{\gamma}\\i_2-i_1\le g_{2^n}+k_{2^n}\\j_2-j_1\le g_{2^n}+k_{2^n}}}  \sum_{A,B\in\Z^{k_{2^n}}}\left(\mu\left(A\cap\sigma^{-(i_2-i_1)}B\right)\mu(A)+\mathcal{E}'_n(A\cap\sigma^{-(i_2-i_1)}B,A))\right)\\&\le\sum_{\substack{ i_1,i_2\in L_n^{\gamma}\\j_1,j_2\in R_n^{\gamma}\\i_2-i_1\le g_{2^n}+k_{2^n}\\j_2-j_1\le g_{2^n}+k_{2^n}}}\sum_{A\in\Z^{k_{2^n}}}\left(\mu(A)^2+\mu(A)^2\psi(g_{2^n})\right)=\gamma^2\left(g_{2^n}+k_{2^n}\right)^22^{2n}Y_{k_{2^n}}\left(1+\psi(g_{2^n})\right),
\end{align}
where we used the same argument as in \eqref{(ii)}.

The upper bound for \textbf{(iii)} can be derived as follows,
\begin{align}\label{(iii,psi)}
\notag \textbf{(iii)}&\le\notag\left(1+\psi(g_{2^n})\right) \sum_{\substack{ i_1,i_2\in L_n^{\gamma}\\j_1,j_2\in R_n^{\gamma}\\i_2-i_1\le g_{2^n}+k_{2^n}\\j_2-j_1>g_{2^n}+k_{2^n}}} \sum_{A,B\in\Z^{k_{2^n}}}\mu(B)\left(\mu\left(A\cap\sigma^{-(i_2-i_1)}B\right)\mu(A)\right.\\&\notag\qquad\qquad\qquad\qquad\qquad\qquad\qquad\qquad\qquad\qquad\qquad\qquad\qquad\left.+\mathcal{E}'_n(A\cap\sigma^{-(i_2-i_1)}B,A))\right)\\&\le\notag\left(1+\psi(g_{2^n})\right) \sum_{\substack{ i_1,i_2\in L_n^{\gamma}\\j_1,j_2\in R_n^{\gamma}\\i_2-i_1\le g_{2^n}+k_{2^n}\\j_2-j_1>g_{2^n}+k_{2^n}}} \sum_{A,B\in\Z^{k_{2^n}}}\mu(B)\left(\mu\left(A\cap\sigma^{-(i_2-i_1)}B\right)\mu(A)\right.\\&\notag\qquad\qquad\qquad\qquad\qquad\qquad\qquad\qquad\qquad\qquad\qquad\qquad\left.+\psi(g_{2^n})\mu(A\cap\sigma^{-(i_2-i_1)}B)\mu(A)\right)\\&\le\left(1+\psi(g_{2^n})\right)^2\sum_{\substack{ i_1,i_2\in L_n^{\gamma}\\j_1,j_2\in R_n^{\gamma}\\i_2-i_1\le g_{2^n}+k_{2^n}\\j_2-j_1>g_{2^n}+k_{2^n}}}Y_{k_{2^n}}^{3/2}=\left(1+\psi(g_{2^n})\right)^2\gamma^32^{3n}(g_{2^n}+k_{2^n})\left(Y_{k_{2^n}}\right)^{3/2},
\end{align}
where the first inequality is obtained by following the same argument as in \eqref{(i, psi)}, in the second inequality the upper bound of $\mathcal{E}'_n(A\cap\sigma^{-(i_2-i_1)}B,A))$ is used, and in the third inequality, we use the arguments presented in \eqref{(iii)}.

Therefore, based on the two upper bounds obtained in \eqref{(ii, psi)}, and \eqref{(iii,psi)}, an upper bound for $\frac{\textbf{(ii)}+\textbf{(iii)}+\textbf{(iv)}}{\E(Q_n)^2}$ is obtained as follows in the $\psi$-mixing setting,
\begin{align}\label{upr bnd Sigma E(Q^2)-E(Q)^2/E(Q)^2 psi}
\frac{\gamma^2\left(g_{2^n}+k_{2^n}\right)^22^{2n}Y_{k_{2^n}}\left(1+\psi(g_{2^n})\right)}{\E\left(Q_{n}\right)^2}+\frac{\left(1+\psi(g_{2^n})\right)^2\gamma^32^{3n}(g_{2^n}+k_{2^n})\left(Y_{k_{2^n}}\right)^{3/2}}{\E\left(Q_{n}\right)^2}.
\end{align}
The first summand is summable as we have
\begin{align}\label{frst sumnd uprbnd psi sngl}
   \notag \frac{\gamma^2\left(g_{2^n}+k_{2^n}\right)^22^{2n}Y_{k_{2^n}}\left(1+\psi(g_{2^n})\right)}{\E\left(Q_{n}\right)^2}&\lesssim \frac{\left(g_{2^n}+k_{2^n}\right)^22^{2n}Y_{k_{2^n}}\left(1+\psi(g_{2^n})\right)}{2^{4n}Y_{k_{2^n}}^2\left(1-\psi(g_{2^n})\right)^2}\\&\lesssim\frac{(n\log2)^2\left(1+\psi(g_{2^n})\right)}{(n\log2)^{4+\eps}\left(1-\psi(g_{2^n})\right)^2}=\frac{\left(1+\psi(g_{2^n})\right)}{(n\log2)^{2+\eps}\left(1-\psi(g_{2^n})\right)^2},
\end{align}
which is summable, where in the first estimate we use \eqref{estmt E^2 for psi} and the second estimate is obtained by the assumption $n^2Y_{k_{n}}\gtrsim (\log n)^{4+\eps}$ and the definition of $k_n$ and $g_n$.

Also, for the second summands, we have 
\begin{align}\label{scnd sumnd uprbnd psi sngl}
   & \notag\frac{\left(1+\psi(g_{2^n})\right)^2\gamma^32^{3n}(g_{2^n}+k_{2^n})\left(Y_{k_{2^n}}\right)^{3/2}}{\E\left(Q_{n}\right)^2}\lesssim \frac{\left(1+\psi(g_{2^n})\right)^22^{3n}(g_{2^n}+k_{2^n})\left(Y_{k_{2^n}}\right)^{3/2}}{2^{4n}Y_{k_{2^n}}^2\left(1-\psi(g_{2^n})\right)^2}\\&\qquad\qquad\qquad\qquad\qquad\qquad\qquad\lesssim\frac{\left(1+\psi(g_{2^n})\right)^2(n\log2)}{(n\log2)^{2+\frac{\eps}{2}}\left(1-\psi(g_{2^n})\right)^2}=\frac{\left(1+\psi(g_{2^n})\right)^2}{(n\log2)^{1+\frac{\eps}{2}}\left(1-\psi(g_{2^n})\right)^2},
\end{align}

 that is summable, as we use \eqref{estmt E^2 for psi} in the first estimate, and the second estimate is obtained using the definition of $k_n$ and $g_n$ and the assumption $n^2Y_{k_{n}}\gtrsim (\log n)^{4+\eps}$, as we have ${n}(Y_{k_{n}})^{1/2}=\left({n^2}Y_{k_{n}}\right)^{1/2}$.

Therefore, for a system with a $\psi$-mixing measure with $\psi(n)\lesssim n^{-\beta}$, for some $\beta>1$, and with the assumption $n^2Y_{k_{n}}\gtrsim (\log n)^{4+\eps}$, we conclude that $\mu\left(\liminf_n G_{n} \right)=1$.

Now, suppose that we have a $\psi$-mixing measure \st $\psi(n)\lesssim n^{-\beta}$, for some $\beta\in(0,1]$. In this case, we assume that $n^2Y_{k_{n}}\gtrsim (\log n)^{4+\frac{2}{\beta}+\eps}$. First, we redefine $g_n$ as $g_n:=C\left(\log n\right)^{\frac{1}{\beta}+1}$, for some constant $C>0$. Note that, analogously to \eqref{E to infty psi >1 singl}, by assumption $n^2Y_{k_{n}}\gtrsim (\log n)^{4+\frac{2}{\beta}+\eps}$, we conclude that $\E\left(Q_{n}(\ulx)\right)\to\infty$. However, to demonstrate that $\sum_n \frac{\E\left(Q_{n}^2\right)-\E\left(Q_{n}\right)^2}{\E\left(Q_{n}\right)^2}<\infty$, we observe that the calculations carried out in \eqref{(i, psi)}-\eqref{(iii,psi)} are valid in this case, as those upper bounds are independent of the decay rate of $\psi$. Thus, we have 
 $$\frac{-5\psi(g_{2^n})-2\psi(g_{2^n})^2-\psi(g_{2^n})^3}{\left(1-\psi(g_{2^n})\right)^2}\lesssim\frac{\textbf{(i)}-\E(Q_n)^2}{\E(Q_n)^2}\lesssim \frac{5\psi(g_{2^n})+2\psi(g_{2^n})^2+\psi(g_{2^n})^3}{\left(1-\psi(g_{2^n})\right)^2}, $$
Therefore, as we assumed, $g_n=C\left(\log n\right)^{\frac{1}{\beta}+1}$, the series $\sum\frac{\textbf{(i)}-\E(Q_n)^2}{\E(Q_n)^2}$ is absolutely convergent.

Furthermore, the upper bound established in \eqref{upr bnd Sigma E(Q^2)-E(Q)^2/E(Q)^2 psi} for $\frac{\textbf{(ii)}+\textbf{(iii)}+\textbf{(iv)}}{\E(Q_n)^2}$ can also be obtained in this setting. So, for the first summand in \eqref{upr bnd Sigma E(Q^2)-E(Q)^2/E(Q)^2 psi}, using the arguments employed in \eqref{frst sumnd uprbnd psi sngl}, we obtain
\begin{align*}
   \frac{\gamma^2\left(g_{2^n}+k_{2^n}\right)^22^{2n}Y_{k_{2^n}}\left(1+\psi(g_{2^n})\right)}{\E\left(Q_{n}\right)^2}&\lesssim\frac{(n\log2)^{\frac{2}{\beta}+2}\left(1+\psi(g_{2^n})\right)}{(n\log2)^{4+\frac{2}{\beta}+\eps}\left(1-\psi(g_{2^n})\right)^2}=\frac{\left(1+\psi(g_{2^n})\right)}{(n\log2)^{2+\eps}\left(1-\psi(g_{2^n})\right)^2},
\end{align*}
 which is summable. Similarly, by following the arguments used in \eqref{scnd sumnd uprbnd psi sngl}, for the second summand in \eqref{upr bnd Sigma E(Q^2)-E(Q)^2/E(Q)^2 psi}, we obtain 
\begin{align}
    \notag\frac{\left(1+\psi(g_{2^n})\right)^2\gamma^32^{3n}(g_{2^n}+k_{2^n})\left(Y_{k_{2^n}}\right)^{3/2}}{\E\left(Q_{n}\right)^2}&\lesssim\frac{\left(1+\psi(g_{2^n})\right)^2(n\log2)^{\frac{1}{\beta}+1}}{(n\log2)^{2+\frac{1}{\beta}+\frac{\eps}{2}}\left(1-\psi(g_{2^n})\right)^2}\\&\notag=\frac{\left(1+\psi(g_{2^n})\right)^2}{(n\log2)^{1+\frac{\eps}{2}}\left(1-\psi(g_{2^n})\right)^2},
\end{align}
which is summable. Hence, for a system equipped with a $\psi$-mixing measure with $\psi(n)\lesssim n^{-\beta}$, for some $\beta\in(0,1]$, under condition $n^2Y_{k_{n}}\gtrsim (\log n)^{4+\frac{2}{\beta}+\eps}$, we have $\mu\left(\liminf_n G_{n} \right)=1$.

 Hence, the proof of this part is complete.
\end{proof}

\begin{proof}[ Proof of Theorem \ref{Th:main for single} {\textbf{Full measure case (b)}}] This part follows from the arguments given in the proof of Theorem \ref{Theorem: Main for diff lngth} {Full measure case (b)}.
\end{proof}

\section{Applications}\label{sec:application}

Here, we present some applications of the obtained results.

\subsection{Subshifts with a Gibbs measure}\label{Subsec:Gibbs}

Assume that the system $(\Omega,\sigma)$ has an invariant probablity measure $\mu$ for which the Gibbs property, namely 

\begin{align*}
K^{-1}\le\frac{\mu(Z_n)}{e^{S_n\phi(\underline{x})-nP}}\le K, \quad \forall \underline{x} \in Z_n,
\end{align*}
holds for some constants $K>1$ and $P$ and a potential $\phi$ on $\Omega$ and every $Z_n$. The \textit{$n$-th variation of $\phi$} is the number,
    $$ var_n(\phi):=\sup \left\{|\phi(\ulx)-\phi(\uly)|:x_0=y_0,\ldots,x_{n-1}=y_{n-1}\right\}.$$
We say that $\phi$ is \textit{weakly H\"older} if there exist $A>0$ and $\alpha\in(0,1)$ \st for all $n\ge 2$, $var_n(\phi)\le A\alpha^n$. A large amount of research has been carried out on systems endowed with a Gibbs measure. For more reading, we refer to \cite[Chapter 1]{B} and \cite{MauldinUrbanski01}. It is well known that any Gibbs measure of a weakly H\"older potential is an exponentially $\psi$-mixing measure as well (see \cite[Lemma 2.4]{MelbournNicol05}). Therefore, Theorem \ref{Theorem: Main for diff lngth} and Theorem \ref{Th:main for single} hold for the system.

\subsection{Dynamical systems arising from a binary discrete renewal process}\label{Exmp:alpha not psi}

In this subsection, we study the applications of Theorem \ref{Theorem: Main for diff lngth} and Theorem \ref{Th:main for single} to systems that are $\alpha$-mixing or $\phi$-mixing but not $\psi$-mixing. We describe a stationary process, as previously discussed in \cite{BLR} and \cite{ACG}, which can be considered as a symbolic dynamical system. 

Let $0<q_i<1$ for some $i\in\N_0$, and consider the Markov chain $(Y_n)_n$ taking values in $\N$ with the following transition probabilities  
\begin{equation*}
    Q_Y(i,j)= \left\{\begin{array}{lcl}
      q_i   & \text{if} \ \  j=0, \\
        1-q_i \ & \text{if} \ \  j=i+1,\\
        0  &  \text{otherwise.}
    \end{array}\right.
\end{equation*}
In simple terms, $(Y_n)_n$ is a process which starts from 0, then moves upward through the states 1,2,$\ldots$ as long as no renewal occurs, and when a renewal occurs, the process eventually returns to 0, and starts a new cycle. Since we assume $0<q_i<1$, all the possible states can communicate, which makes the process irreducible.

If the return time to the first 0 is defined as follows,
$$\tau_0:=\inf\{n\ge1:X_n=0\},$$
then $\mathbb{P}(\tau_0>m)=\prod_{i=0}^{m-1}(1-q_i)$. Therefore, $\E(\tau_0)=\sum_{m\ge1}\prod_{i=0}^{m-1}(1-q_i)$, and by considering the condition $\sum_{m\ge1}\prod_{i=0}^{m-1}(1-q_i)<\infty$, the mean return time to a state is finite, consequently, $(Y_n)_n$ is positive recurrent and hence a stationary process. Now, one can define the process $(X_n)_n$ as follows, according to $(Y_n)_n$, $X_n=\mathbb{1}_{\left\{Y_n=0\right\}},$ for all $n\ge0$.

The process $(X_n)_n$ provides less information compared to $(Y_n)_n$. In fact, it is a process that indicates whether a renewal has occurred in the process $(Y_n)_n$. In the literature, $(X_n)_n$ is called a \textit{binary discrete renewal process}. In \cite[Proposition 3.1]{ACG}, it is proved that $(X_n)_n$ is $\alpha$-mixing. Moreover, if $q_i\to q_{\infty}$, for some  $q_{\infty}\in(0,1)$ or 
\begin{equation*}
    q_i=\left\{\begin{array}{lcl}
     \epsilon_0 & \text{if}\ \ i\  \text{is odd,}\\
      \epsilon_1 & \text{if}\ \ i\  \text{is even,}
     \end{array}\right.
\end{equation*}
for some $\epsilon_0,\epsilon_1>0$ according to \cite[Remark 3.2]{ACG}, $(X_n)_n$ is exponentially $\phi$-mixing. Therefore, Theorem \ref{Theorem: Main for diff lngth} and Theorem \ref{Th:main for single} hold for the dynamical system generated by the process $(X_n)_n$.

Note that $(X_n)_n$ is not a $\psi$-mixing. If we consider two events $A_k=\{Y_0=k\}$ and $B_k=\{Y_n=k+n\}$ for some $k\ge 0$, then $\mathbb{P}(B_k\mid A_k)$, which is the probability that no renewal occurs up to the $n$-th component, is equal to $\prod_{j=k}^{k+n-1}(1-q_j)$. So,

$$\frac{\mathbb{P}(B_k\cap A_k)}{\mathbb{P}(B_k)\mathbb{P}(A_k)}=\frac{\mathbb{P}(B_k\mid A_k)}{\mathbb{P}(B_k)}=\frac{\prod_{j=k}^{k+n-1}(1-q_j)}{\mathbb{P}(Y_n=k+n)}\nrightarrow 1 \ \ \ \text{as} \qquad n\to\infty,$$
as the top tends to 1 and the bottom is strictly less than 1.

\section*{AI Declaration}
Grammarly and ChatGPT-6 were used to improve the wording and grammar of some sentences. Otherwise, AI was not used at all during the preparation of this
manuscript or in solving any of the problems.

 \end{document}